\documentclass[11pt]{amsart}
\usepackage[T1]{fontenc}
\usepackage{mathtools,amssymb}
\usepackage{bm,mathrsfs,bbm}
\usepackage{tikz,tikz-cd}
\usetikzlibrary{
    arrows.meta,
    calc,
    decorations.pathmorphing,
    matrix,
    positioning
}
\usepackage{graphicx,booktabs,array,xcolor,longtable}
\usepackage{enumitem,appendix}
\usepackage{comment}
\usepackage[disable]{todonotes}
\usepackage[
    textwidth=17cm,
    textheight=9in,
    hmarginratio=1:1,
    vmarginratio=1:1,
    footskip=18pt,
    marginparwidth=2.6cm
]{geometry}
\usepackage[
    colorlinks=true,
    linkcolor=red,
    citecolor=cyan,
    filecolor=cyan,
    urlcolor=blue,
    menucolor=cyan
]{hyperref}

\theoremstyle{plain}
\newtheorem{theorem}{Theorem}[section]
\newtheorem{proposition}[theorem]{Proposition}
\newtheorem{lemma}[theorem]{Lemma}
\newtheorem{corollary}[theorem]{Corollary}

\theoremstyle{definition}
\newtheorem{definition}[theorem]{Definition}

\newtheorem{remark}[theorem]{Remark}

\newcommand{\Z}{\mathbf{Z}}
\newcommand{\Q}{\mathbf{Q}}
\newcommand{\R}{\mathbf{R}}
\newcommand{\C}{\mathbf{C}}
\newcommand{\h}{\mathcal{H}}
\newcommand{\imaxis}{\left]0,i\infty\right[}
\newcommand{\SL}{\mathrm{SL}}
\newcommand{\ba}{{\boldsymbol a}}
\newcommand{\bb}{{\boldsymbol b}}
\newcommand{\bc}{{\boldsymbol c}}
\newcommand{\bu}{{\boldsymbol u}}
\newcommand{\bv}{{\boldsymbol v}}
\newcommand{\boldw}{{\boldsymbol w}}
\newcommand{\bx}{{\boldsymbol x}}
\newcommand{\by}{{\boldsymbol y}}
\newcommand{\bz}{{\boldsymbol z}}
\newcommand{\bs}{{\boldsymbol s}}
\newcommand{\bzero}{{\boldsymbol 0}}
\newcommand{\CL}{\mathrm{Cl}}

\title{The Mahler measure of $1+x_1+x_2+x_3+x_4+x_5$}

\author{François Brunault}
\address{UMPA, ENS de Lyon, 46 allée d'Italie, 69007 Lyon, France}
\email{francois.brunault@ens-lyon.fr}

\author{Weijia Wang}
\address{School of Mathematics, Shandong University, 27 Shanda South Road, 250100 Jinan, Shandong, China}
\email{weijiawang@sdu.edu.cn}

\thanks{W. Wang is supported by the National Natural Science Foundation of China (Grant No. 1250012812).}

\date{\today}

\begin{document}

\begin{abstract}
    We prove the Rodriguez Villegas conjecture relating the Mahler measure of the polynomial $1+x_1+x_2+x_3+x_4+x_5$ to the $L$-value at $s=5$ of a cusp form of weight $4$ and level $6$. The main ingredients are a modular parametrisation due to Straub and Zudilin for the the probability density function of a $3$-step random walk, and a length reduction method for triple modular values associated to Eisenstein series with elliptic parameters.
\end{abstract}

\maketitle

\section{Introduction}

The (logarithmic) Mahler measure $m(P)$ of a complex polynomial $P(x_1,\ldots,x_n)$ is defined as the average of $\log |P|$ on the unit torus $|x_1| = \cdots = |x_n| = 1$. The Mahler measure of a univariate polynomial $P(x) = a_d x^d + \cdots + a_0$ can be expressed through Jensen's formula
\begin{equation*}
    m(P) = \log |a_d| + \sum_{\substack{P(\alpha)=0 \\ |\alpha| \geqslant 1}} \log |\alpha|,
\end{equation*}
where the sum is taken over the roots $\alpha$ of $P$ outside the unit circle (counted with multiplicity).

In the multivariate setting, the Mahler measure of polynomials with integer coefficients has deep connections with special values of $L$-functions. For instance, the Boyd conjectures \cite{Boy98} predict that the Mahler measure of certain families of two-variable polynomials $P_k(x,y)$ is related to the $L$-value $L(E_k,2)$, where $E_k$ is the elliptic curve with equation $P_k(x,y)=0$. Deninger \cite{Den97} established a general framework explaining the link between Mahler measures and the theory of regulator maps. In particular, the Boyd conjectures would follow from the Beilinson conjectures expressing $L(E_k,2)$ in terms of a regulator map defined on the $K$-theory group $K_2(E_k)$. We refer the reader to the book \cite{BZ20} for an introduction to the Mahler measure and more details on its relation with $L$-functions.

Of particular interest is the Mahler measure $m_n$ of the linear polynomial $1+x_1+\cdots+x_n$. This measure can be thought of as an invariant of a random walk in the complex plane consisting of $n+1$ steps of length $1$. Jensen's formula gives $m_1=0$, while $m_2$ and $m_3$ were evaluated by Smyth \cite[Appendix 1]{Boy81}:
\begin{align*}
    m_2 & = L'(\chi,-1) = \frac{3 \sqrt{3}}{4\pi} L(\chi,2) & 
    m_3 & = -14 \zeta'(-2) = \frac{7}{2\pi^2} \zeta(3),
\end{align*}
where $\chi$ is the non-trivial Dirichlet character modulo $3$.

While Smyth's proofs used Jensen's formula and a direct manipulation of the integrals, the appearance of the Dirichlet $L$-function $L(\chi,s)$ and the Riemann zeta function was later given a conceptual explanation. At the 2003 BIRS workshop on the Mahler measure \cite{BLRVD03}, Maillot \cite[Section 8]{BLRVD03} put forward the idea that for a certain class of polynomials $P(x_1,\ldots,x_n)$ called exact, the Mahler measure of $P$ should be related to the cohomology of the variety
\begin{equation*}
    W_P \colon P(x_1,\ldots,x_n) = P\left(\frac{1}{x_1}, \ldots, \frac{1}{x_n}\right) = 0.
\end{equation*}
In the case of $m_2$, the variety $W_P$ consists of the two points $(\zeta_3, \zeta_3^{-1})$ and $(\zeta_3^{-1}, \zeta_3)$ where $\zeta_3$ is a primitive cubic root of unity. The associated motivic cohomology group $H^1_{\mathcal{M}}(W_P, \Q(2))$ is related to~$L(\chi,2)$ via the Beilinson conjecture (known in this case by Borel's theorem). In the case of $m_3$, the variety~$W_P$ consists of three lines arranged in a triangle, and it can be seen that the motivic cohomology of the singular locus of~$W_P$ (consisting of three points) gives rise to $\zeta(3)$.

Following Maillot's suggestion, Rodriguez Villegas \cite[Section 8]{BLRVD03} was led to formulate the following conjectures for the next two linear Mahler measures:
\begin{align*}
    m_4 & = -L'(f^{(3)}_{15}, -1) = 6 \Bigl(\frac{\sqrt{15}}{2\pi}\Bigr)^5 L(f^{(3)}_{15}, 4) & m_5 & = -8 L'(f^{(4)}_6, -1) = 3 \Bigl(\frac{\sqrt{6}}{\pi}\Bigr)^6 L(f^{(4)}_6, 5),
\end{align*}
where $f^{(3)}_{15} =$ \href{https://www.lmfdb.org/ModularForm/GL2/Q/holomorphic/15/3/d/b/}{15.3.d.b} is a newform of weight $3$ and level $15$, and $f^{(4)}_6 =$ \href{https://www.lmfdb.org/ModularForm/GL2/Q/holomorphic/6/4/a/a/}{6.4.a.a} is a newform of weight~$4$ and level $6$ (we have corrected here the rational factors appearing in the formulas). This is substantiated by the modularity of the respective Maillot varieties (see \cite{PTV92} and \cite[p.~150]{SV12} for~$m_4$, and \cite{HSVV01} for $m_5$). Let us also mention that the motivic cohomology classes on $W_P$ associated to certain~$4$-variable modular Mahler measures have been made explicit by Tri\d{\^e}u \cite{T25}, who also proved the relation with $L$-values conditionally on Beilinson's conjecture.

In this paper, we settle the conjecture for $m_5$.

\begin{theorem} \label{main thm}
    The Rodriguez Villegas conjecture is true:
    \begin{equation*}
        m_5 = m(1+x_1+x_2+x_3+x_4+x_5) = -8 L'(f^{(4)}_6,-1),
    \end{equation*}
    where $f^{(4)}_6$ is the unique newform of weight $4$ on $\Gamma_0(6)$.
\end{theorem}

We now give an outline of the ideas of the proof. Recently, the first author \cite{Bru23} proved another conjecture of Boyd and Rodriguez Villegas, namely that $m((1+x)(1+y)+z)$ is equal to $-2 L'(E,-1)$, where $E$ is an elliptic curve of conductor 15. In this case the Maillot variety is birational to $E$. The proof can be summarised as follows. Lal\'\i n \cite{Lal15} made Maillot's idea precise by showing that this measure is proportional to a regulator involving the $K$-group $K_4(E)$. The rest of the proof is modular in nature, as it turns out that $E$ is isomorphic to the modular curve $X_1(15)$. It can be decomposed into four steps:
\begin{enumerate}
    \item[(1)] Write the Lal\'\i n element in terms of explicit modular units on $X_1(15)$.
    \item[(2)] Define elements in the $K_4$ group of $X_1(N)$ for arbitrary $N$.
    \item[(3)] Compute the regulators of these elements using the theory of multiple modular values developed by Manin \cite{Man05, Man06} and Brown \cite{Bro17, Bro19}.
    \item[(4)] Compute these multiple modular values in terms of $L$-values of modular forms using analytic methods.
\end{enumerate}
Given a newform $f$ of weight $k \geqslant 2$ and level $\Gamma_1(N)$, the Beilinson conjecture relates the $L$-value $L'(f,-1)$ to the motivic cohomology of the fibre product $E_1(N)^{k-2}$ of the universal elliptic curve $E_1(N)$ over the modular curve $Y_1(N)$. A natural approach to the $m_4$ and $m_5$ conjectures is thus to construct elements in the relevant motivic cohomology group, and compute their regulators in terms of multiple modular values. Although we are not able to perform Steps (1), (2), (3) above, we manage to express $m_5$ in terms of triple modular values associated to Eisenstein series, thanks to a result of Straub and Zudilin \cite{SZ20}. The key idea in \cite{SZ20} is to view the $6$-step random walk underlying $m_5$ as the convolution of two $3$-step walks, and to use a modular parametrisation of the probability density function of the latter. Although we bypass the need for regulators, the price to pay is that we have to find out which combinations of triple Eisenstein values can be reduced to single $L$-values of modular forms. Once this is done, we may extend the methods in \cite{BZ23}, in particular the length reduction, to do the computation.

Similar strategies can be applied to the other Rodriguez Villegas conjecture on $m_4$, and to the recent conjecture on $m_7$ by Matuzas~\cite{Matuzas}, which we are addressing in companion works. For $m_4$, the modular parametrisation only goes from a cusp to a CM point. The reduction of such Eisenstein integrals is achieved using generalisations of Levin's identity~\cite{Levin}. For $m_7$, the relevant identity involves triple Eisenstein values at other critical integers. Applying a dual variant of the method in this paper reduces these values to single $L$-values. For further details, please see~\cite{BW26}.

The plan of this paper is as follows. In Section \ref{sec Eis}, we introduce the Eisenstein series used throughout the paper. They come in two flavours: the series $k_\bx$ indexed by an elliptic parameter $\bx \in (\R/\Z)^2$, which satisfy a nice transformation formula (Lemma \ref{lem Ek modular}), and the series $G^{(k)}_\bx$, which have rational Fourier coefficients. A crucial ingredient is that these two kinds of series satisfy so-called Borisov--Gunnells relations, which we work out in Section \ref{sec BG}. We express $m_5$ in terms of triple Eisenstein values of level $6$ in Section \ref{sec m5 MEV}. Sections \ref{sec diff} to \ref{sec int constants} are devoted to the computation of an appropriate combination $R(\bx, \by, \bz)$ of triple Eisenstein values at generic elliptic parameters $\bx, \by, \bz$ satisfying $\bx+\by+\bz=\bzero$. Section \ref{sec diff} establishes the length reduction for the derivatives of $R$. The resulting double Eisenstein values are then computed in Section \ref{sec RZ} using the Rogers--Zudilin method. This gives an expression for the derivatives of $R$ in terms of Mellin transforms of modular forms and zeta values. In Section \ref{sec integration}, we integrate back this expression. The integration constants are determined in Section \ref{sec int constants}. Finally, we prove our main theorem in Section \ref{sec proof}.

\subsection{Tool and computational resource disclosure}

Following the disclosure recommendations of the Leiden Declaration
on Artificial Intelligence and Mathematics \cite{Lei26}, we describe the use of AI tools in this work.

Although the strategy of the proof and its detailed execution were clear to us, the computations were considerably more involved than in \cite{BZ23}, and we resorted to Claude Opus 5.5 (Anthropic) to perform several of them. Claude wrote the code for these computations. We fully checked the computations in Sections~\ref{sec BG}, \ref{sec diff} and~\ref{sec RZ} by hand, and partly those in Section~\ref{sec integration}. The computations in Sections~\ref{sec int constants} and~\ref{sec proof} (Fourier expansions, linear algebra and decompositions in explicit bases of modular forms) were carried out with this code, and we checked them in part; the intermediate data are given in the text so that they can be verified independently. Moreover, the final result agrees with the formula conjectured by Rodriguez Villegas, which provides an independent global check of the computations.

Claude also helped us overcome two key technical difficulties. It came up with a linear relation between products of Eisenstein series of total weight $4$ (Corollary \ref{cor BG weight 4}); we do not know whether this relation already appears in the literature. Claude also suggested using distribution relations for Eisenstein series (Section \ref{sec int constants}) to pin down the integration constants in Theorem \ref{thm R Lvalue}. Finally, it provided us with a reference for the modularity of the Maillot variety underlying $m_5$. Further details on the use of AI are given at the relevant places in the text. Apart from the use of Claude to check spelling, grammar and style, we wrote the paper entirely ourselves and we take full responsibility for its content.

\subsection{Acknowledgements}

We would like to thank Riccardo Pengo and Wadim Zudilin for their interest in this work and the countless stimulating discussions around the Mahler measure.

\subsection{Notation}

For $z \in \C$, we write $e(z) = \exp(2\pi i z)$. We also denote by $e$ the induced function on~$\C / \Z$.

Let $\h = \{\tau \in \C : \mathrm{Im}(\tau) > 0\}$ be the upper half-plane. For $\tau \in \h$ and $\alpha \in \R$, we write $q^\alpha = e(\alpha\tau)$. Given a congruence subgroup $\Gamma$ of $\SL_2(\Z)$ and an integer $k \geqslant 1$, we denote by $M_k(\Gamma)$, respectively $S_k(\Gamma)$, the space of modular forms, respectively cusp forms, of weight $k$ on $\Gamma$. Given an integer $N \geqslant 1$, the congruence subgroups $\Gamma(N) \subset \Gamma_1(N) \subset \Gamma_0(N)$ are defined by
\begin{align*}
    \Gamma(N) & = \left\{\gamma \in \SL_2(\Z): \; \gamma \equiv \left(\begin{smallmatrix} 1 & 0 \\ 0 & 1 \end{smallmatrix}\right) \bmod{N} \right\}, \\
    \Gamma_1(N) & = \left\{\gamma \in \SL_2(\Z): \; \gamma \equiv \left(\begin{smallmatrix} 1 & * \\ 0 & 1 \end{smallmatrix}\right) \bmod{N} \right\}, \\
    \Gamma_0(N) & = \left\{\gamma \in \SL_2(\Z): \; \gamma \equiv \left(\begin{smallmatrix} * & * \\ 0 & * \end{smallmatrix}\right) \bmod{N} \right\}.
\end{align*}

For an integer $k \geqslant 0$, let $\tilde{B}_k(X)$ denote the $k$th Bernoulli polynomial, so that $\tilde{B}_0(X) = 1$, $\tilde{B}_1(X) = X-\tfrac12$, $\tilde{B}_2(X) = X^2-X+\tfrac16$\dots For an element $x \in \R/\Z$, we write $B_k(x) = \tilde{B}_k(\tilde{x})$, where $\tilde{x}$ is the unique representative of $x$ satisfying $0 \leqslant \tilde{x} < 1$.

Given a condition $Z$, we define $\delta_Z = 1$ if $Z$ holds, and $\delta_Z = 0$ otherwise.

\section{Eisenstein series} \label{sec Eis}

In this section we introduce the Eisenstein series that will be used in this paper, and give their relevant properties. These series originally arose in the work of Eisenstein and Kronecker \cite{Wei76} as double series indexed by a lattice $\Z\tau+\Z$ in the complex plane. Here we will only need their $q$-expansions, which are given in \cite[Lemma 34]{BZ23}.

In what follows, $k \geqslant 1$ is an integer standing for the weight, and $\bx =(x_1,x_2) \in (\R/\Z)^2$ denotes an elliptic parameter, corresponding to the point $x_1\tau+x_2$ in the complex torus $\C/(\Z\tau+\Z)$. For an element $x \in \R/\Z$, we define
\begin{equation*}
    h(x) = \begin{cases} \frac{1+e(x)}{1-e(x)} & \textrm{if } x \neq 0, \\
    0 & \textrm{if } x=0.
    \end{cases}
\end{equation*}
Note that $h(-x) = -h(x)$ for every $x \in \R/\Z$. 

\begin{definition} \label{def kx}
    Let $k \geqslant 1$ be an integer, $\bx = (x_1,x_2) \in (\R/\Z)^2$ and $\tau \in \h$. We define
    \begin{equation} \label{eq Fourier kx}
        k_\bx(\tau) = a_0(k_\bx) - \sum_{\substack{m \geqslant 1 \\ n \in \R_{>0} \\ n \equiv x_1 \bmod{1}}} e(mx_2) n^{k-1} q^{mn} + (-1)^{k+1} \sum_{\substack{m \geqslant 1 \\ n \in \R_{>0} \\ n \equiv -x_1 \bmod{1}}} e(-mx_2) n^{k-1} q^{mn},
    \end{equation}
with
\begin{align*}
a_0(1_\bx) & = \begin{cases} B_1(x_1) & \text{if } x_1 \neq 0, \\
-\frac12 h(x_2) & \text{if } x_1 = 0,
\end{cases} \\
a_0(k_\bx) & = \frac{B_k(x_1)}{k} \qquad (k \geqslant 2).
\end{align*}
\end{definition}

Note the parity property $k_{-\bx} = (-1)^k k_\bx$. If $k$ is even, the series $k_\bzero$ is a multiple of the classical Eisenstein series $E_k$ of weight $k$:
\begin{align*}
    k_\bzero & = \frac{B_k}{k} E_k, & & E_k = 1 - \frac{2k}{B_k} \sum_{n=1}^{\infty} \sigma_{k-1}(n) q^n,
\end{align*}
where $\sigma_{k-1}(n) = \sum_{d \mid n} d^{k-1}$. If $k \geqslant 4$, then $k_\bzero \in M_k(\SL_2(\Z))$, while $2_\bzero$ is only a quasi-modular form.

An important property of the Eisenstein series $k_\bx$ is their transformation formula~\cite[Lemma 35]{BZ23}. Recall that for a function $f : \h \to \C$, an integer $k \in \Z$ and a matrix $\gamma = (\begin{smallmatrix} a & b \\ c & d \end{smallmatrix}) \in \SL_2(\Z)$, the slash action in weight $k$ is defined by
\begin{equation*}
    (f |_k \gamma) (\tau) = (c\tau+d)^{-k} f\left(\frac{a\tau+b}{c\tau+d}\right).
\end{equation*}

\begin{lemma} \label{lem Ek modular}
    Let $k \geqslant 1$ be an integer, and $\bx \in (\R/\Z)^2$. In the case $k=2$, assume $\bx \neq \bzero$. Then for any $\gamma \in \SL_2(\Z)$, we have
\begin{equation} \label{Ek modular}
k_\bx \bigr|_k \gamma = k_{\bx \gamma},
\end{equation}
where $\bx\gamma$ means the multiplication of the row vector $\bx$ by $\gamma$. In the case $k=2$ and $\bx = \bzero$, we have, for any $\gamma = (\begin{smallmatrix}
    a & b \\ c & d
\end{smallmatrix}) \in \SL_2(\Z)$,
\begin{equation*}
    \left(2_\bzero \bigr|_2 \gamma\right)(\tau) = 2_\bzero(\tau) + \frac{1}{2\pi i} \frac{c}{c\tau+d}. 
\end{equation*}
\end{lemma}

\begin{proof}
    The first statement is~\cite[Lemma 35]{BZ23}. The second one follows from \cite[Proposition 6]{Zag08}.
\end{proof}

Specialising the elliptic parameter $\bx$ to torsion points in $(\R/\Z)^2$, we obtain Eisenstein series for congruence subgroups of $\SL_2(\Z)$. More precisely, in the rest of this article, we will identify $(\Z/N\Z)^2$ with a subgroup of $(\R/\Z)^2$ by mapping $(x_1,x_2) \mod N$ to the class of $(\frac{x_1}{N}, \frac{x_2}{N})$ in $(\R/\Z)^2$. When the level $N$ is clear from the context, we write
\begin{equation*}
    k_{(x_1,x_2)} = k_{(x_1/N, x_2/N)} \qquad ((x_1,x_2) \in (\Z/N\Z)^2).
\end{equation*}
It follows from Lemma \ref{lem Ek modular} that for every $k \geqslant 1$ and $\bx \in (\Z/N\Z)^2$, the Eisenstein series $k_\bx$ belongs to $M_k(\Gamma(N))$, except in the case $k=2$ and $\bx = \bzero$. Moreover, for an elliptic parameter $\bx = (0,x)$ with $x \in \Z/N\Z$, $x \neq 0$, the function $k_{(0,x)}$ is a modular form of weight $k$ on $\Gamma_1(N)$.

If $\bx$ is not torsion in $(\R/\Z)^2$, then $k_\bx$ is not a modular form, but in view of Lemma \ref{lem Ek modular}, it should still be thought of as a weight $k$ object.

\begin{definition} \label{def Gkx}
Let $k \geqslant 1$ be an integer, and $\bx = (x_1, x_2) \in (\R/\Z)^2$. We define
\begin{equation} \label{eq Fourier Gkx}
G^{(k)}_\bx(\tau) = a_0(G^{(k)}_\bx) + \Bigg(\sum_{\substack{m, n \in \R_{>0} \\ (m, n) \equiv \bx \bmod{1}}} + (-1)^k \sum_{\substack{m, n \in \R_{>0} \\ (m, n) \equiv -\bx \bmod{1}}} \Bigg) m^{k-1} q^{mn},
\end{equation}
with
\begin{align*}
a_0(G^{(1)}_\bx) & = \begin{cases}
-B_1(x_2) & \text{if } x_1 = 0 \text{ and } x_2 \neq 0, \\
-B_1(x_1) & \text{if } x_1 \neq 0 \text{ and } x_2 = 0, \\
0 & \text{otherwise,}
\end{cases} \\
(k \geqslant 2) \qquad a_0(G^{(k)}_\bx) & = \begin{cases}
- \frac{B_k(x_1)}{k} & \text{if } x_2 = 0, \\
0 & \text{if } x_2 \neq 0.
\end{cases}
\end{align*}
\end{definition}

For $N$-torsion elliptic parameters, the series $G^{(k)}_\bx$ are partial Fourier transforms of the series $k_\bx$.

\begin{lemma} \label{lem E DFT}
    Let $k \geqslant 1$ be an integer, $x_1 \in \R/\Z$ and $u \in \frac{1}{N}\Z/\Z$. Then
    \begin{equation*}
        \sum_{x_2 \in \Z/N\Z} e(-u x_2) k_{(x_1, x_2/N)}(\tau) = -N G^{(k)}_{(x_1, u)}(N\tau).
    \end{equation*}
\end{lemma}

\begin{proof}
    This follows from the Fourier expansions \eqref{eq Fourier kx} and \eqref{eq Fourier Gkx}, the only issue being the constant term in the case where $k=1$ and $x_1 = 0$. We distinguish the cases $u = 0$ and $u \neq 0$. In the first case, we have
    \begin{equation*}
        \sum_{x_2 \in \Z/N\Z} e(-u x_2) a_0(1_{(0,x_2/N)}) = -\frac12 \sum_{x_2 \in \Z/N\Z} h(x_2/N) = 0 = - N a_0(G^{(1)}_{(0, u)}),
    \end{equation*}
    where we used the fact that $h$ is odd. In the case $u \neq 0$, we use the identity
    \begin{equation*}
        \frac{1+\zeta}{1-\zeta} = -1 -\frac{1}{N} \sum_{k=0}^{N-1} (2k-N-1) \zeta^k,
    \end{equation*}
    valid for any $N$th root of unity $\zeta \neq 1$. From this, a straightforward computation gives
    \begin{equation*}
        \sum_{x_2 \in \Z/N\Z} e(-u x_2) \cdot \Bigl(-\frac12 h(x_2/N)\Bigr) = N B_1(u) = - N a_0(G^{(1)}_{(0,u)}). \qedhere
    \end{equation*}
\end{proof}

It follows from Lemma \ref{lem E DFT} that if $\bx = (x_1,x_2)$ is $N$-torsion and $x_1 \neq 0$, then $G^{(k)}_\bx(N\tau)$ is a modular form of weight $k$ on $\Gamma(N)$.

\section{Borisov--Gunnells relations for products of Eisenstein series} \label{sec BG}

Borisov and Gunnells \cite{BG03} showed that pairwise products of Eisenstein series for the group $\Gamma_1(N)$ satisfy linear relations. Such relations were generalised and made explicit in \cite{Bru25} for the group $\Gamma(N)$. We also refer the reader to the work of Paşol \cite{Pas26} for the analogue of these results for closely related Eisenstein series.

\subsection{Borisov--Gunnells relations for the series \texorpdfstring{$k_\bx$}{k\_x}} \label{subsec BG kx}

These relations were established in \cite[Theorem~1]{Bru25} under the assumption that the elliptic parameters are non-zero. We will need a slight extension of this result allowing vanishing parameters. The precise statement (Theorem \ref{thm BG E}) was obtained with AI assistance.

Let $k \geqslant 2$ be an integer. For a homogeneous polynomial $P(X,Y) = \sum_{k_1+k_2=k-2} c_{k_1, k_2} X^{k_1} Y^{k_2}$ of degree $k-2$ with complex coefficients, and $\bu, \bv \in (\R/\Z)^2$, we write
\begin{equation*}
    P[\bu, \bv] = \sum_{k_1+k_2=k-2} c_{k_1, k_2} (k_1+1)_\bu (k_2+1)_\bv.
\end{equation*}
We also introduce constants $\alpha_P, \beta_P, \gamma_P \in \C$ that are linear in $P$ and defined on monomials by
\begin{equation*}
    \alpha_{X^{k_1} Y^{k_2}} = \frac{(-1)^{k_2+1}}{k_2+1}, \qquad \beta_{X^{k_1} Y^{k_2}} = \frac{(-1)^{k_1+1}}{k_1+1}, \qquad \gamma_{X^{k_1} Y^{k_2}} = (-1)^{k_1+k_2+1} \frac{k_1! k_2!}{(k_1+k_2+1)!}.
\end{equation*}

\begin{theorem} \label{thm BG E}
    Let $k \geqslant 2$ be an integer, and let $P(X,Y)$ be a homogeneous polynomial of degree $k-2$. Let $\bu, \bv, \boldw \in (\R/\Z)^2$ such that $\bu+\bv+\boldw=\bzero$, with the following restrictions:
    \begin{itemize}
        \item if $\bu = \bzero$, then $X \mid P$;
        \item if $\bv = \bzero$, then $Y \mid P$;
        \item if $\boldw = \bzero$, then $(X+Y) \mid P$.
    \end{itemize}
    Then
    \begin{equation} \label{eq BG E}
        P(X,Y)[\bu, \bv] + P(-X-Y, X)[\bv, \boldw] + P(Y, -X-Y)[\boldw, \bu] = \alpha_P k_\bu + \beta_P k_\bv + \gamma_P k_\boldw.
    \end{equation}
\end{theorem}

\begin{proof}
    If all the parameters $\bu, \bv, \boldw$ are non-zero, this is \cite[Theorem 1]{Bru25}. In general, we use a limit argument. Assume for example that $\bu = \bzero$ and $\bv, \boldw \neq \bzero$. Then all the Eisenstein series $\ell_\bu$ arising in the left-hand side of \eqref{eq BG E} have $\ell \geqslant 2$. From Definition \ref{def kx}, we have $\ell_{(0,\varepsilon)}(\tau) \to \ell_\bzero(\tau)$ as $\varepsilon \to 0$. Moreover, the other Eisenstein series $\ell'_\bv$ and $\ell'_\boldw$ that occur are continuous in $\bv$ and $\boldw$, respectively, as long as $\bv$ and $\boldw$ are non-zero \cite[Lemma 38]{BZ23}. Using \eqref{eq BG E} with $\bu' = (0, \varepsilon)$, $\bv' = \bv - (0, \varepsilon)$ and $\boldw' = \boldw$, and letting $\varepsilon \to 0$, gives the desired identity. The cases $\bv = \bzero$ and $\boldw = \bzero$ are dealt with similarly, the only remaining case being $\bu = \bv = \boldw = \bzero$. In that case, we use $\bu' = (0, \varepsilon)$, $\bv' = (0, \varepsilon)$ and $\boldw' = (0, -2\varepsilon)$ and conclude as above by letting $\varepsilon \to 0$.
\end{proof}

For vanishing parameters, Theorem \ref{thm BG E} produces ``degenerate'' relations that seem to be new. In particular, the following degenerate identity in weight $4$, detected by AI before the general version of Theorem \ref{thm BG E}, will be needed later.

\begin{corollary} \label{cor BG weight 4}
    For any $\bx$ in $(\R/\Z)^2 \setminus \{\bzero\}$, we have
    \begin{equation*}
        1_\bx 3_\bx - (2_\bx)^2 = \tfrac13 \cdot 4_\bx + \tfrac12 \cdot 4_\bzero.
    \end{equation*}
\end{corollary}

\begin{proof}
    We use Theorem \ref{thm BG E} with $k = 4$, $P = X^2$, $\bu = \bzero$, $\bv = \bx$ and $\boldw = -\bx$. This gives the relation
    \begin{equation*}
        3_\bzero 1_\bx + 3_\bx 1_{-\bx} + 2 \cdot 2_\bx 2_{-\bx} + 1_\bx 3_{-\bx} + 1_{-\bx} 3_\bzero = -4_\bzero - \tfrac13 \cdot 4_\bx - \tfrac13 \cdot 4_{-\bx}.
    \end{equation*}
    The parity relations $\ell_{-\bx} = (-1)^\ell \ell_\bx$, implying in particular $3_\bzero = 0$, give the identity in the desired form.
\end{proof}

\subsection{Borisov--Gunnells relations for the series \texorpdfstring{$G^{(k)}_\bx$}{G\^{}(k)\_x}} \label{subsec BG Gtype}

To produce relations for the Eisenstein series $G^{(k)}_\bx$, our idea was to start with the relations for $k_\bx$ in Theorem \ref{thm BG E}, take their partial Fourier transforms with respect to suitable elliptic parameters, and use Lemma \ref{lem E DFT}. Again, the precise statement (Theorem \ref{thm BG G}) was obtained with AI assistance.

For a polynomial $P(X,Y)$ and integers $k_1, k_2 \geqslant 0$, let $[P]_{k_1, k_2}$ denote the coefficient of $X^{k_1} Y^{k_2}$ in~$P$.

\begin{theorem} \label{thm BG G}
    Let $k \geqslant 2$ be an integer, and let $P(X,Y)$ be a homogeneous polynomial of degree $k-2$. Let $t, t', t'' \in \R/\Z$ such that $t+t'+t''=0$, with the following restrictions:
    \begin{itemize}
        \item if $t = 0$, then $X \mid P$;
        \item if $t' = 0$, then $Y \mid P$;
        \item if $t'' = 0$, then $(X+Y) \mid P$.
    \end{itemize}
    Then, for every $x, y \in \R/\Z$, we have
    \begin{equation} \label{eq BG G}
        \begin{split}
            & \sum_{k_1+k_2 = k-2} \Bigl([P(X,Y)]_{k_1, k_2} G^{(k_1+1)}_{(t,x)} G^{(k_2+1)}_{(t',y)} + [P(-X-Y, X)]_{k_1, k_2} G^{(k_1+1)}_{(t', y-x)} G^{(k_2+1)}_{(t'', -x)} \\
            & \qquad \qquad \qquad+ [P(Y, -X-Y)]_{k_1, k_2} G^{(k_1+1)}_{(t'',-y)} G^{(k_2+1)}_{(t,x-y)} \Bigr) \\
            & = - \alpha_P \delta_{y=0} G^{(k)}_{(t,x)} - \beta_P \delta_{x=0} G^{(k)}_{(t',y)} - \gamma_P \delta_{x=y} G^{(k)}_{(t'',-x)}.
        \end{split}
    \end{equation}
\end{theorem}

\begin{proof}
    Thanks to the assumptions on $P$, both sides of \eqref{eq BG G} are continuous with respect to $x$ and $y$. It therefore suffices to prove the identity when $x$ and $y$ are $N$-torsion. We use Theorem \ref{thm BG E} with parameters of the form $\bu = (t, p/N)$, $\bv = (t', q/N)$ and $\boldw = (t'', -(p+q)/N)$, with $p, q \in \Z/N\Z$. Let us compute the partial Fourier transform of the left-hand side of \eqref{eq BG E}. Thanks to Lemma \ref{lem E DFT}, we have
    \begin{equation*}
        \sum_{p,q \in \Z/N\Z} e(-px-qy) (k_1+1)_\bu (k_2+1)_\bv = N^2 G^{(k_1+1)}_{(t,x)}(N\tau) G^{(k_2+1)}_{(t',y)}(N\tau).
    \end{equation*}
    This accounts for the first term inside the sum in \eqref{eq BG G}. For the second term, we compute
    \begin{equation*}
        \begin{split}
        \sum_{p,q \in \Z/N\Z} e(-px-qy) (k_1+1)_\bv (k_2+1)_\boldw & = \sum_{p,q \in \Z/N\Z} e(-px-qy) (k_1+1)_{(t',q/N)} (k_2+1)_{(t'',-(p+q)/N)} \\
        (r = -p-q) \qquad \quad & = \sum_{q,r \in \Z/N\Z} e((q+r) x - qy) (k_1+1)_{(t',q/N)} (k_2+1)_{(t'',r/N)} \\
        & = \sum_{q,r \in \Z/N\Z} e(q(x-y)+rx) (k_1+1)_{(t',q/N)} (k_2+1)_{(t'',r/N)} \\
        & = N^2 G^{(k_1+1)}_{(t', y-x)}(N\tau) G^{(k_2+1)}_{(t'', -x)}(N\tau).
        \end{split}
    \end{equation*}
    Similarly,
    \begin{equation*}
        \sum_{p,q \in \Z/N\Z} e(-px-qy) (k_1+1)_\boldw (k_2+1)_\bu = N^2 G^{(k_1+1)}_{(t'', -y)}(N\tau) G^{(k_2+1)}_{(t, x-y)}(N\tau).
    \end{equation*}
    Turning to the right-hand side of \eqref{eq BG E}, the partial Fourier transform is given by
    \begin{align*}
        \sum_{p,q \in \Z/N\Z} e(-px-qy) k_\bu & = \sum_{p,q \in \Z/N\Z} e(-px-qy) k_{(t,p/N)} \\
        & = N \cdot \delta_{y=0} \sum_{p \in \Z/N\Z} e(-px) k_{(t, p/N)} \\
        & = -N^2 \cdot \delta_{y=0} G^{(k)}_{(t,x)}(N\tau),
    \end{align*}
    where we used Lemma \ref{lem E DFT} again. The partial Fourier transforms of $k_\bv$ and $k_\boldw$ are computed in a similar way. Combining these computations, we get \eqref{eq BG G} after replacing $\tau$ by $\tau/N$.
\end{proof}

\section{Expressing \texorpdfstring{$m_5$}{m5} as a triple Eisenstein value} \label{sec m5 MEV}

In this section, we will rewrite $m_5$ as a sum of triple Eisenstein values. The modular parametrisation of $m_5$ in this section is due to Straub and Zudilin~\cite{SZ20}.

We begin by recalling the notation introduced in~\cite{SZ20}. For any $n\geqslant 2$, let $p_n$ denote the probability density of an $n$-step uniform random walk. The cumulative distribution is
\[
P_n(r)=\int_{0}^{r}p_n(t)dt,\quad 0\leqslant r\leqslant n.
\]
The Mahler measure can be expressed in terms of the $3$-step density
\begin{equation}\label{eq:sz-m5}
m_5=2\int_0^3p_3(t)P_3(t)\log t \, dt
=\log3-\int_0^3P_3(t)^2\frac{dt}{t}.
\end{equation}
By~\cite[Section 5]{SZ20}, $p_3$ admits a modular parametrisation using the Hauptmodul $\alpha$ for $\Gamma_0(12)$ given by
\begin{equation*}
\alpha(\tau)=3\frac{\eta(2\tau)^2\eta(12\tau)^4}
{\eta(4\tau)^4\eta(6\tau)^2}.
\end{equation*}
As $y\to 0+$, for positive integers $m$, the eta functions satisfy $\eta(miy)\sim(my)^{-1/2}e^{-\pi/(12my)}$. It can be seen that $\alpha$ parametrises $(i\infty,0)\to (0,1)$.

To cover the remaining interval $(1,3)$, we consider another Hauptmodul, obtained by the Möbius transformation
\[
\beta(\tau)=\frac{3-\alpha(\tau)}{\alpha(\tau)+1}=3\frac{\eta(\tau)^4\eta(4\tau)^4\eta(6\tau)^{10}} {\eta(2\tau)^{10}\eta(3\tau)^4\eta(12\tau)^4}:(i\infty,0)\to(3,1).
\]
So we split \eqref{eq:sz-m5} at $t=1$
and use these two parametrisations to obtain
\begin{align*}
m_5=\log3&+\int_0^\infty P_3(\alpha(iy))^2\frac{d}{dy}\log\alpha(iy)dy\\
&-\int_0^\infty P_3(\beta(iy))^2\frac{d}{dy}\log\beta(iy)dy.
\end{align*}
 Since
\[
\int_0^\infty \frac{d}{dy}\log\beta(iy)dy=\log \beta(i\infty)-\log \beta(0)=\log 3,
\]
this is equivalent to
\begin{equation}\label{eq sz m5}
\begin{aligned}
m_5=&\int_0^\infty P_3(\alpha(iy))^2\frac{d}{dy}\log\alpha(iy)dy\\
&\quad+\int_0^\infty\bigl(1-P_3(\beta(iy))^2\bigr)\frac{d}{dy}\log\beta(iy)dy.
\end{aligned}  
\end{equation}

The group $\Gamma_0(12)$ has index $2$ in $\Gamma_0(6)$. There are exactly two cosets, represented by
\[
I,\quad \begin{pmatrix}1&0\\6&1\end{pmatrix}.
\]
It can be observed from the order of vanishing at the cusps that
\[
\beta(z)=\alpha\left(\frac{z}{6z+1}\right).
\]

The logarithmic derivative of the eta quotients gives level $\Gamma_0(12)$ Eisenstein series
\begin{gather*}
   \frac{1}{2\pi i}\frac{d\log \alpha}{d\tau}=\frac{1}{6}\bigl(E_2(2\tau)-4E_2(4\tau)-3E_2(6\tau)+12E_2(12\tau)\bigr),\\
   \frac{1}{2\pi i}\frac{d\log \beta}{d\tau}=\frac{1}{6}\bigl(E_2(\tau)-5E_2(2\tau)-3E_2(3\tau)+4E_2(4\tau)+15E_2(6\tau)-12E_2(12\tau)\bigr).
\end{gather*}
Since the Sturm bound of $\Gamma_0(12)$ in weight $2$ is $4$, one can check using the first 4 terms of the $q$-expansions that
\begin{equation*}
d\log \alpha(\tau)=2\pi i A_2(2\tau)d\tau,
\qquad d\log \beta(\tau)=2\pi i B_2(2\tau)d\tau,
\end{equation*}
where $A_2$ and $B_2$ are defined, using the notation of Section \ref{sec Eis}, by
\[
A_2 = 8\cdot 2_{(0,1)}+4\cdot 2_{(0,2)}, \qquad B_2 = 8\cdot 2_{(3,1)}+4\cdot 2_{(0,2)}.
\]
Here we work in level $N=6$, so that $k_{(x_1,x_2)}$ means $k_{(x_1/6,x_2/6)}$ for $x_1,x_2 \in \Z/6\Z$.

On the positive imaginary axis, the first part of $p_3$ satisfies
\[
p_3(\alpha(\tau))d\alpha(\tau)=12 F_3(2\tau)d\tau,
\]
where we normalise the Eisenstein series of~\cite[Section 5]{SZ20} by setting
\[
F_3(\tau)=8\cdot 3_{(0,2)}(2\tau)-3_{(0,2)}(\tau).
\]
It follows that
\[
  p_3(\beta(\tau))d\beta(\tau)=12 G_3(2\tau)d\tau,
\]
where the Eisenstein series $G_3$ is obtained through
\begin{align*}
    G_3(\tau)&=F_3(\tau)|_3 \begin{pmatrix} 1 & 0 \\ 3 & 1 \end{pmatrix}\\
    &=3_{(0,2)}(\tau/2)-7\cdot 3_{(0,2)}(\tau)-8\cdot 3_{(0,2)}(2\tau).
\end{align*}
The Eisenstein series $F_3(2\tau)$ and $G_3(2\tau)$ are again of level $\Gamma_0(12)$ with nebentypus $\chi_{-3}$. Checking the Fourier coefficients up to the Sturm bound yields
\begin{align*}
F_3 & =4\cdot 3_{(0,1)}-5\cdot 3_{(0,2)},\\
G_3 & =4\cdot 3_{(3,1)}-5\cdot 3_{(0,2)}.
\end{align*}

Define their Eichler integrals
\begin{equation*}
\mathcal{F}(z)=-6\int_z^{i\infty} F_3(\tau)d\tau,\quad
\mathcal{G}(z)=6\int_z^{i\infty} G_3(\tau)d\tau.
\end{equation*}
Integrating from $i\infty$ and using $P_3(0)=0$ and $P_3(3)=1$, we see
\begin{align*}
P_3(\alpha(z))&=12\int_{i\infty}^z F_3(2\tau)d\tau
=-6\int_{2z}^{i\infty} F_3(\tau)d\tau=\mathcal{F}(2z),\\
P_3(\beta(z))-1&=12\int_{i\infty}^z G_3(2\tau)d\tau
=-6\int_{2z}^{i\infty} G_3(\tau)d\tau=-\mathcal{G}(2z).
\end{align*}

We can now express $m_5$ as triple Eisenstein values.
\begin{proposition}\label{prop tripleEis}
We have
\begin{equation*}
m_5=\frac{7\zeta(3)}{\pi^2}
-72\pi i\bigl(\Lambda(B_2,G_3,G_3)-\Lambda(A_2,F_3,F_3)\bigr).
\end{equation*}
Precisely, the two triple Eisenstein values of level $N=6$ are
\begin{align*}
    \Lambda(B_2,G_3,G_3)&=\Lambda\bigl(8\cdot 2_{(3,1)}+4\cdot 2_{(0,2)},\,4\cdot 3_{(3,1)}-5\cdot 3_{(0,2)},\,4\cdot 3_{(3,1)}-5\cdot 3_{(0,2)}\bigr),\\
    \Lambda(A_2,F_3,F_3)&=\Lambda\bigl(8\cdot 2_{(0,1)}+4\cdot 2_{(0,2)},\,4\cdot 3_{(0,1)}-5\cdot 3_{(0,2)},\,4\cdot 3_{(0,1)}-5\cdot 3_{(0,2)}\bigr).
\end{align*}

\end{proposition}
\begin{proof}
    As $z$ goes from $0$ to $i\infty$, $\alpha(z)$ decreases from $1$ to $0$
and $\beta(z)$ increases from $1$ to $3$. Recall that $d\log\alpha(z)=2\pi i A_2(2z)dz$ and $d\log\beta(z)=2\pi i B_2(2z)dz$. Changing variable with $\tau=2z$ we obtain
\begin{align*}
\int_{i\infty}^0 P_3(\alpha(z))^2d\log\alpha(z)
&=-\pi i\int_0^{i\infty} A_2(\tau)\mathcal{F}(\tau)^2d\tau,\\
\int_0^{i\infty}\bigl(1-P_3(\beta(z))^2\bigr)d\log\beta(z)
&=\pi i\int_0^{i\infty} B_2(\tau)\bigl(2\mathcal{G}(\tau)-\mathcal G(\tau)^2\bigr)d\tau.
\end{align*}
By~\eqref{eq sz m5}, we get
\[
m_5=\pi i\int_0^{i\infty}
\left(B_2(z)(2\mathcal{G}(z)-\mathcal{G}(z)^2)+A_2(z)\mathcal{F}(z)^2\right)dz.
\]

Meanwhile, for $f=F_3$ or $G_3$ and $z=iy$, the shuffle relation gives
\[
\left(\int_z^{i\infty} f(\tau)d\tau\right)^2
=2\int_{y<t_1<t_2<\infty} f(it_1)f(it_2)\,d(it_1)\,d(it_2).
\]
From this we obtain
\[
m_5=12\pi i\Lambda(B_2,G_3)-72\pi i\bigl(\Lambda(B_2,G_3,G_3)-\Lambda(A_2,F_3,F_3)\bigr).
\]

Finally, we get
\begin{align*}
\Lambda(B_2,G_3) &=-\int_0^\infty G_3(iy) \left(\int_0^y B_2(it)dt\right)dy\\ &=\frac{1}{\pi i}\int_0^{i\infty} G_3(z)\log\beta(z/2)\, dz\\
&=\frac{1}{6\pi i}\int_{1}^{3}p_3(\beta)\log \beta \, d\beta.
\end{align*}
The integral here is nothing more than
\[
m_3=m(1+x_1+x_2+x_3)=\frac{7\zeta(3)}{2\pi^2}.\qedhere
\]
\end{proof}

\section{Differentiating multiple Eisenstein values} \label{sec diff}

The next step in our method is to reduce linear combinations of triple Eisenstein values to double Eisenstein values. We do this by computing derivatives with respect to elliptic parameters as in \cite[Section 7]{BZ23}. However, as explained in the introduction, an additional difficulty here is that we do not know a priori which linear combinations should be differentiated. At the formal level, there are many possible triple Eisenstein values: each of the three elliptic parameters can be taken in $\{\bx, \by, \bz\}$, and we also need to find the right Borisov--Gunnells relations to perform the length reduction. The search space is large, but in the end, finding the right combination boils down to a linear algebra problem. With some assistance from AI, we solved this problem and found the following combination:
\begin{align*}
    R(\bx, \by, \bz) & = \Lambda(2_\bx, 3_\by + 3_\bz, 3_\by + 3_\bz) + \Lambda(2_\by, 3_\bx + 3_\bz, 3_\bx + 3_\bz) + \Lambda(2_\bz, 3_\bx + 3_\by, 3_\bx + 3_\by) \\
    & \quad - 2 \Lambda(2_\bx, 3_\bx + 3_\by + 3_\bz, 3_\bx + 3_\by + 3_\bz) + 2 \Lambda(2_\bx, 3_\bx, 3_\bx),
\end{align*}
defined for any $\bx, \by, \bz$ in $(\R/\Z)^2 \setminus \{\bzero\}$. Note the symmetry relation $R(\bx, \by, \bz) = R(\bx, \bz, \by)$.

Our main theorem in this section (Theorem \ref{thm R deriv}) asserts that for generic parameters $\bx, \by, \bz$ satisfying $\bx+\by+\bz=\bzero$, the derivatives of $R(\bx, \by, \bz)$ can be reduced to a combination of double Eisenstein values. Specifically, we consider the following derivatives. Write $\bx = (x_1, x_2)$, $\by = (y_1, y_2)$ and $\bz = (z_1, z_2)$, where the first coordinates $x_1, y_1, z_1$ are fixed. Then the derivative $\partial R/\partial x_2$ means that we consider a fixed $y_2$ and let $x_2$ vary, the parameter $z_2 = -x_2-y_2$ being determined by $x_2$. Similarly, the derivative $\partial R/\partial y_2$ is computed with $x_2$ fixed.

Before proceeding, we recall the rules for differentiating the multiple Eisenstein values~\cite[Example 42]{BZ23}. For parameters $\bx, \by, \bz$ in $(\R/\Z)^2$ with non-vanishing second coordinates $x_2,y_2,z_2$, we have
\begin{equation} \label{Lambda diff}
\begin{split}
\frac{\partial}{\partial x_2} \Lambda(2_\bx, 3_\by, 3_\bz) & = \Lambda(1_\bx 3_\by, 3_\bz) \\
\frac{\partial}{\partial y_2} \Lambda(2_\bx, 3_\by, 3_\bz) & = \Lambda(2_\bx, 2_\by 3_\bz) - \Lambda(2_\bx 2_\by, 3_\bz) \\
\frac{\partial}{\partial z_2} \Lambda(2_\bx, 3_\by, 3_\bz) & = a_0(2_\bz) \Lambda(2_\bx, 3_\by) - \Lambda(2_\bx, 3_\by 2_\bz).
\end{split}
\end{equation}

Our first length reduction involves a diagonal triple Eisenstein value.

\begin{proposition} \label{prop diag diff}
    For $\bx = (x_1, x_2) \in (\R/\Z)^2$ with $x_1$ fixed and $x_2 \neq 0$, we have
    \begin{equation*}
        \frac{\partial}{\partial x_2} \Lambda(2_\bx, 3_\bx, 3_\bx) = \tfrac13 \Lambda(4_\bx, 3_\bx) + \tfrac12 \Lambda(4_\bzero, 3_\bx)+ a_0(2_\bx) \Lambda(2_\bx, 3_\bx).
    \end{equation*}
\end{proposition}

\begin{proof}
    We compute using \eqref{Lambda diff}
    \begin{align*}
        \frac{\partial}{\partial x_2} \Lambda(2_\bx, 3_\bx, 3_\bx) & = \Lambda(1_\bx 3_\bx, 3_\bx) + \Lambda(2_\bx, 2_\bx 3_\bx) - \Lambda(2_\bx 2_\bx, 3_\bx) + a_0(2_\bx) \Lambda(2_\bx, 3_\bx) - \Lambda(2_\bx, 3_\bx 2_\bx) \\
        & = \Lambda(1_\bx 3_\bx, 3_\bx) - \Lambda(2_\bx 2_\bx, 3_\bx) + a_0(2_\bx) \Lambda(2_\bx, 3_\bx).
    \end{align*}
The result now follows from Corollary \ref{cor BG weight 4}.
\end{proof}

We now tackle $R(\bx, \by, \bz)$.

\begin{theorem} \label{thm R deriv}
    For $\bx = (x_1, x_2)$, $\by = (y_1,y_2)$ and $\bz = (z_1, z_2)$ in $(\R/\Z)^2$ such that $\bx+\by+\bz = \bzero$, we have, in the domain $x_2, y_2, z_2 \neq 0$,
    \begin{align*}
        \frac{\partial}{\partial x_2} R(\bx, \by, \bz) & = \Lambda\left( \tfrac16 \cdot 4_\bx + \tfrac32 \cdot 4_\by + \tfrac56 \cdot 4_\bz, 3_\bx\right) + \Lambda\left(-\tfrac13 \cdot 4_\bx + 4_\by + \tfrac13 \cdot 4_\bz - 4_\bzero, 3_\by\right) \\
        & \qquad + \Lambda\left(-\tfrac56 \cdot 4_\bx + \tfrac12 \cdot 4_\by + \tfrac12 \cdot 4_\bz - 4_\bzero, 3_\bz\right) \\
        & \qquad + a_0(2_\bx) \left(-2 \Lambda(2_\bx, 3_\by + 3_\bz) + \Lambda(2_\by, 3_\bx + 3_\bz) + \Lambda(2_\bz, 3_\bx + 3_\by)\right) \\
        & \qquad + a_0(2_\bz) \left(\Lambda(2_\bx, 2 \cdot 3_\bx + 3_\by + 3_\bz) - \Lambda(2_\by, 3_\bx + 3_\bz)\right), \\
        \frac{\partial}{\partial y_2} R(\bx, \by, \bz) & = \Lambda\left(\tfrac23 \cdot 4_\by - \tfrac23 \cdot 4_\bz, 3_\bx\right) + \Lambda\left(\tfrac12 \cdot 4_\bx + \tfrac12 \cdot 4_\by - \tfrac16 \cdot 4_\bz, 3_\by\right) \\
        & \qquad + \Lambda\left(-\tfrac12 \cdot 4_\bx + \tfrac16 \cdot 4_\by - \tfrac12 \cdot 4_\bz, 3_\bz\right) \\
        & \qquad + a_0(2_\by) \left(-\Lambda(2_\bx, 2 \cdot 3_\bx + 3_\by + 3_\bz) + \Lambda(2_\bz, 3_\bx + 3_\by)\right) \\
        & \qquad + a_0(2_\bz) \left(\Lambda(2_\bx, 2 \cdot 3_\bx + 3_\by + 3_\bz) - \Lambda(2_\by, 3_\bx + 3_\bz)\right).
    \end{align*}
\end{theorem}

\begin{proof}
    To illustrate the mechanism, we compute the $x_2$-derivative of the first term in $R(\bx, \by, \bz)$. Using \eqref{Lambda diff}, we find
    \begin{align*}
        \frac{\partial}{\partial x_2} \Lambda(2_\bx, 3_\by + 3_\bz, 3_\by + 3_\bz) & = \Lambda(1_\bx (3_\by + 3_\bz), 3_\by + 3_\bz) - \Lambda(2_\bx, 2_\bz (3_\by + 3_\bz)) + \Lambda(2_\bx 2_\bz, 3_\by + 3_\bz) \\
        & \quad - a_0(2_\bz) \Lambda(2_\bx, 3_\by + 3_\bz) + \Lambda(2_\bx, (3_\by + 3_\bz) 2_\bz) \\
        & = \Lambda(1_\bx (3_\by + 3_\bz) + 2_\bx 2_\bz, 3_\by + 3_\bz) - a_0(2_\bz) \Lambda(2_\bx, 3_\by + 3_\bz).
    \end{align*}
    Similarly, we have
    \begin{align*}
        \frac{\partial}{\partial x_2} \Lambda(2_\by, 3_\bx + 3_\bz, 3_\bx + 3_\bz) & = \Lambda(2_\by (2_\bz - 2_\bx), 3_\bx + 3_\bz) + a_0(2_\bx - 2_\bz) \Lambda(2_\by, 3_\bx + 3_\bz), \\
        \frac{\partial}{\partial x_2} \Lambda(2_\bz, 3_\bx + 3_\by, 3_\bx + 3_\by) & = \Lambda(-1_\bz (3_\bx + 3_\by) - 2_\bz 2_\bx, 3_\bx + 3_\by) + a_0(2_\bx) \Lambda(2_\bz, 3_\bx + 3_\by).
    \end{align*}
    Let us deal with the fourth term in $R(\bx, \by, \bz)$. To ease notation, we write $3_\bs = 3_\bx + 3_\by + 3_\bz$. Then
    \begin{align*}
        \frac{\partial}{\partial x_2} \Lambda(2_\bx, 3_\bs, 3_\bs) & = \Lambda(1_\bx 3_\bs, 3_\bs) + \Lambda(2_\bx, 2_\bx 3_\bs) - \Lambda(2_\bx, 2_\bz 3_\bs) - \Lambda(2_\bx 2_\bx, 3_\bs) + \Lambda(2_\bx 2_\bz, 3_\bs) \\
        & \quad + a_0(2_\bx) \Lambda(2_\bx, 3_\bs) - a_0(2_\bz) \Lambda(2_\bx, 3_\bs) - \Lambda(2_\bx, 3_\bs 2_\bx) + \Lambda(2_\bx, 3_\bs 2_\bz) \\
        & = \Lambda(1_\bx 3_\bs + 2_\bx (2_\bz - 2_\bx), 3_\bs) + a_0(2_\bx - 2_\bz) \Lambda(2_\bx, 3_\bs)
    \end{align*}
    The $x_2$-derivative of the fifth term in $R(\bx, \by, \bz)$ has been determined in Proposition \ref{prop diag diff}. Summing these expressions, we see that $\partial R/\partial x_2$ takes the form $\Lambda(A, 3_\bx) + \Lambda(B, 3_\by) + \Lambda(C, 3_\bz)$, up to constant terms. Explicitly,
    \begin{align*}
        A & = -2 \cdot 1_\bx 3_\by - 2 \cdot 1_\bx 3_\bz - 1_\bz 3_\bx - 1_\bz 3_\by - 2_\bx 2_\by - 3 \cdot 2_\bx 2_\bz + 2_\by 2_\bz \\
        & \qquad - 2 \cdot 1_\bx 3_\bx + 2 \cdot (2_\bx)^2 + \tfrac23 \cdot 4_\bx + 4_\bzero \\
        & = -2 \cdot 1_\bx 3_\by - 2 \cdot 1_\bx 3_\bz - 1_\bz 3_\bx - 1_\bz 3_\by - 2_\bx 2_\by - 3 \cdot 2_\bx 2_\bz + 2_\by 2_\bz,
    \end{align*}
    where we used Corollary \ref{cor BG weight 4}. Similarly,
    \begin{align*}
        B & = - 1_\bx 3_\by - 1_\bx 3_\bz - 1_\bz 3_\bx - 1_\bz 3_\by - 2 \cdot 2_\bx 2_\bz - \tfrac23 \cdot 4_\bx - 4_\bzero \\
        C & = - 1_\bx 3_\by - 1_\bx 3_\bz - 2_\bx 2_\by - 2_\bx 2_\bz + 2_\by 2_\bz - \tfrac23 \cdot 4_\bx - 4_\bzero.
    \end{align*}
    
    The next step is to reduce these combinations of products to single Eisenstein series, using the Borisov--Gunnells relations established in Theorem \ref{thm BG E} and Corollary \ref{cor BG weight 4}. Specifically, we apply this theorem in weight $k=4$ with the polynomial $P = XY$. This gives the relation:
    \begin{equation*}
        \mathrm{BG}_{\bu,\bv,\boldw}: \qquad 2_\bu 2_\bv - 2_\bu 2_\boldw - 2_\bv 2_\boldw - 1_\boldw 3_\bu - 1_\boldw 3_\bv = \tfrac12 \cdot 4_\bu + \tfrac12 \cdot 4_\bv - \tfrac16 \cdot 4_\boldw,
    \end{equation*}
    for any $\bu, \bv, \boldw$ in $(\R/\Z)^2 \setminus \{\bzero\}$ such that $\bu + \bv + \boldw = \bzero$. We use it with permutations of the triple $(\bx, \by, \bz)$, and take suitable linear combinations. We obtain
    \begin{align*}
        & (\mathrm{BG}_{\bx, \by, \bz} + 2 \cdot \mathrm{BG}_{\by, \bz, \bx}) & & A = \tfrac16 \cdot 4_\bx + \tfrac32 \cdot 4_\by + \tfrac56 \cdot 4_\bz, \\
        & (\mathrm{BG}_{\bx, \by, \bz} + \mathrm{BG}_{\by, \bz, \bx}) & & B= -\tfrac13 \cdot 4_\bx + 4_\by + \tfrac13 \cdot 4_\bz - 4_\bzero, \\
        & (\mathrm{BG}_{\by, \bz, \bx}) & & C = -\tfrac56 \cdot 4_\bx + \tfrac12 \cdot 4_\by + \tfrac12 \cdot 4_\bz - 4_\bzero.
    \end{align*}
    Collecting the constant terms that arose during the computations gives the desired final expression for the $x_2$-derivative of $R$.

    The computation of the $y_2$-derivative of $R$ is similar. The derivative takes the form $\Lambda(A', 3_\bx) + \Lambda(B', 3_\by) + \Lambda(C', 3_\bz)$ up to constant terms, with
    \begin{align*}
        & (\mathrm{BG}_{\bx, \by, \bz}) & & B' = \tfrac12 \cdot 4_\bx + \tfrac12 \cdot 4_\by - \tfrac16 \cdot 4_\bz \\
        & (- \mathrm{BG}_{\bx, \bz, \by}) & & C' = - \tfrac12 \cdot 4_\bx + \tfrac16 \cdot 4_\by - \tfrac12 \cdot 4_\bz \\
        & & & A' = B' + C' = \tfrac23 \cdot 4_\by - \tfrac23 \cdot 4_\bz. \qedhere
    \end{align*}
\end{proof}

\section{The Rogers--Zudilin method} \label{sec RZ}

In this section, we continue the length reduction process and compute double Eisenstein values in terms of $L$-values of single modular forms, following the Rogers--Zudilin method in \cite[Section 8]{BZ23}. We do this in higher generality than in \cite{BZ23}, for arbitrary weights and parameters. Using Theorem \ref{thm R deriv}, this will give an expression of the derivatives of $R(\bx, \by, \bz)$ in terms of $L$-functions.

We refer to \cite[Section 2.8]{BZ23} for the definition of the generalised Mellin transform $\mathcal{M}(f,s)$ of a function $f$ on the imaginary axis $\imaxis$ (with suitable assumptions on the behaviour of $f(\tau)$ as $\tau$ tends to $0$ and $i\infty$). For $s_0 \in \C$, we denote by $\mathcal{M}^*(\cdot, s_0)$ the regularised value of $\mathcal{M}(f,s)$ at $s=s_0$.

Our main result in this section is the following theorem. A special case will be given in Corollary~\ref{cor DEV} at the end of the section.

\begin{theorem} \label{thm DEV}
    Let $k,\ell \geqslant 2$ be integers, and let $\bu = (u_1, u_2)$, $\bv = (v_1, v_2)$ in $(\R/\Z)^2$, with $\bu \neq \bzero$ if $k=2$, and $\bv \neq \bzero$ if $\ell=2$. Then
    \begin{equation*}
        \mathrm{Im}(\Lambda(k_\bu, \ell_\bv)) = T + U
    \end{equation*}
    with
    \begin{align*}
        T & = \frac{1}{4\pi} \mathcal{M}^*(G^{(k-1)}_{(u_1, v_2)} G^{(\ell-1)}_{(v_1, -u_2)} - G^{(k-1)}_{(u_1, -v_2)} G^{(\ell-1)}_{(v_1, u_2)}, 0), \\
        U & = -\frac{1}{4\pi} a_0(G^{(\ell-1)}_{(v_1, -u_2)}) \mathcal{M}^*(G^{(k-1)}_{(u_1, v_2)}, 0) + \frac{1}{4\pi} a_0(G^{(\ell-1)}_{(v_1, u_2)}) \mathcal{M}^*(G^{(k-1)}_{(u_1, -v_2)}, 0).
    \end{align*}
\end{theorem}

\begin{remark}
\begin{enumerate}
    \item In the simplest case $k = \ell = 2$ and $\bu, \bv$ are $N$-torsion, the imaginary part of the double Eisenstein value is essentially the regulator integral associated to a pair of Siegel units~\cite[Section 4]{BZ23}. In this case Theorem \ref{thm DEV} follows from the main result of~\cite{Bru16}.
    \item In the special case $k = 2$, $\ell$ is arbitrary and all the coordinates of $\bu$ and $\bv$ are non-zero, the formula was obtained in~\cite[Theorem 61]{BZ23}. Our proof will follow the same route.
    \item If $\bu$ and $\bv$ are $N$-torsion, with $u_1 \neq 0$ if $k = 3$, and $v_1 \neq 0$ if $\ell = 3$, then the function inside the Mellin transform in $T$ is a modular form of weight $(k-1)+(\ell-1) = k+\ell-2$ on $\Gamma(N)$. If moreover it is a cusp form (or more generally, if a linear combination of such modular forms is a cusp form), then the Mellin transform has no pole at $s=0$, and the regularised value is simply the value at $s=0$.
\end{enumerate}
\end{remark}

Before proving the theorem, we give a few properties of the Hurwitz zeta function and of the periodic zeta function. These functions are defined for $x \in \R/\Z$ and $s \in \C$, $\mathrm{Re}(s)>1$, by
\begin{align} \label{eq def zeta}
    \zeta(x,s) & = \sum_{\substack{y \in \R_{>0} \\ y \equiv x \bmod{1}}} \frac{1}{y^s} & \hat{\zeta}(x,s) & = \sum_{n=1}^\infty \frac{e(nx)}{n^s}.
\end{align}
For $x \in \R/\Z$, the function $s \mapsto \zeta(x,s)$ has a meromorphic continuation to $\C$, with a simple pole at $s=1$ with residue $1$. We define $\zeta^*(x,1) = \lim_{s \to 1} \bigl(\zeta(x,s) - 1/(s-1)\bigr)$.

\begin{lemma} \label{lem zeta}
    \begin{enumerate}
        \item For $x \in \R/\Z$, we have $\zeta^*(x,1) - \zeta^*(-x,1) = -i\pi \, h(x)$.
        
        \item For $x \in \R/\Z$ and $n \geqslant 1$, with $x \neq 0$ in the case $n=1$, we have
        \begin{equation*}
            \zeta(x, 1-n) = -\frac{B_n(x)}{n}.
        \end{equation*}
        In particular, we have $\zeta(-x,1-n) = (-1)^n \zeta(x,1-n)$. In the case $x = 0$ and $n = 1$, we have $\zeta(0, 0) = \zeta(0) = -1/2$.
        
        \item For $x \in \R/\Z$ and $n \geqslant 1$, with $x \neq 0$ in the case $n=1$, we have
        \begin{equation*}
            \hat{\zeta}(x, n) + (-1)^n \hat{\zeta}(-x, n) = -\frac{(2\pi i)^n}{n!} B_n(x).
        \end{equation*}
                
        \item (Hurwitz's formula). We have
        \begin{equation*}
            \hat{\zeta}(x, 1-s) = (2\pi)^{-s} \Gamma(s) \bigl(e^{\pi i s/2} \zeta(x, s) + e^{-\pi i s/2} \zeta(-x, s)\bigr).
        \end{equation*}

        \item For $x \in \R/\Z$ and $n \geqslant 2$, we have $\hat{\zeta}(-x, 1-n) = (-1)^n \hat{\zeta}(x, 1-n)$.

    \end{enumerate}
\end{lemma}

\begin{proof}
    \begin{enumerate}
    \item We may assume $x \neq 0$. By \cite[13.21]{WW21}, we have $\zeta^*(x,1) = - \Gamma'(x)/\Gamma(x)$ for $0 < x < 1$. Taking the logarithmic derivative of Euler's reflection formula $\Gamma(x) \Gamma(1-x) = \pi/\sin(\pi x)$ gives the result.

    \item See \cite[Proposition 9.3]{AIK14}.
    
    \item See \cite[Theorem 4.11]{AIK14}.
        
    \item See \cite[(9.11)]{AIK14}.
    
    \item This follows from (4). \qedhere
    \end{enumerate}
\end{proof}

\begin{proof}[Proof of Theorem \ref{thm DEV}]
    We follow the proof and notation of~\cite[Section 8]{BZ23}. Define $a,b,c,d \colon \R \to \C$ by
    \begin{align*}
        a(m) & = -e(-mu_1), & c(m) & = -e(mv_2), \\
        b(n) & = \delta_{n \equiv u_2 \bmod{1}}, & d(n) & = \delta_{n \equiv v_1 \bmod{1}}
    \end{align*}
    and
    \begin{align*}
        C_1 & = a_0(k_{(u_2, -u_1)}), \\
        C_2 & = -2\pi a_0(\ell_\bv), \\
        S_1(y) & = \sum_{\substack{m_1 \geqslant 1 \\ n_1 \in \R_{>0}}} (a(m_1) b(n_1) + (-1)^k a(-m_1) b(-n_1)) n_1^{k-1} e^{-2\pi m_1 n_1/y}, \\
        S_2(y) & = \sum_{\substack{m_2 \geqslant 1 \\ n_2 \in \R_{>0}}} (c(m_2) d(n_2) + (-1)^\ell c(-m_2) d(-n_2)) \frac{n_2^{\ell-2}}{m_2} e^{-2\pi m_2 n_2 y}.
    \end{align*}
    Let $\tilde{E}^{(\ell)}_\bv$ be the unique primitive of $2\pi i \ell_\bv$ whose regularised value at $i\infty$ is zero. Then we have
    \begin{equation*}
        \mathrm{Im}(\Lambda(k_\bu, \ell_\bv)) = -\frac{1}{2\pi} \mathrm{Im}(I^{(k,\ell)}_{\bu, \bv}) = -\frac{1}{2\pi} \mathrm{Im}(T_1 + T_2 + T_3),
    \end{equation*}
    where
    \begin{align*}
        T_1 & = i^k \int_0^\infty S_1(y) S_2(y) \frac{dy}{y^k}, \\
        T_2 & = i^k C_1 \int_0^\infty \tilde{E}^{(\ell)}_\bv(iy) \frac{dy}{y^k}, \\
        T_3 & = i^k C_2 \int_0^\infty k_{(u_2, -u_1)}\Bigl(\frac{i}{y}\Bigr) \frac{dy}{y^{k-1}}.
    \end{align*}
    We first deal with $T_1$; the terms $T_2$ and $T_3$ are essentially $L$-values of Eisenstein series and will be considered later. Introduce the following series $H^{(k)}_\bx$ for $\bx = (x_1,x_2) \in (\R/\Z)^2$:
    \begin{equation*}
        H^{(k)}_\bx(\tau) = a_0(H^{(k)}_\bx) + \sum_{m,n \geqslant 1} \bigl(e(m x_1 + n x_2) + (-1)^k e(-m x_1 - n x_2) \bigr) n^{k-1} q^{mn},
    \end{equation*}
    with
    \begin{align*}
        a_0(H^{(1)}_\bx) & = \frac12 \left(h(x_1) + h(x_2)\right), \\
        (k \geqslant 2) \qquad a_0(H^{(k)}_\bx) & = (-1)^k \hat{\zeta}(-x_2,1-k).
\end{align*}

We have
    \begin{equation} \label{eq T1 1}
    \mathrm{Im}(T_1) = \frac{i^{-k-1}}{2} \int_0^\infty \left(H^{(k-1),0}_{(u_1,v_2)}\Bigl(\frac{i}{y}\Bigr) G^{(\ell-1),0}_{(v_1,-u_2)}(iy) - H^{(k-1),0}_{(u_1,-v_2)}\Bigl(\frac{i}{y}\Bigr) G^{(\ell-1),0}_{(v_1,u_2)}(iy) \right) \frac{dy}{y^k},
    \end{equation}
    where $F^0 = F-a_0(F)$ denotes the series $F$ with its constant term removed.

    We now need to transform the $H$-type series into $G$-type series.

\begin{lemma} \label{lem Hk transform}
    Let $k \geqslant 1$ and $\bx = (x_1, x_2) \in (\R/\Z)^2$. We have
    \begin{equation*}
        H^{(k)}_\bx\Bigl(\frac{i}{y}\Bigr) = (iy)^k G^{(k)}_\bx(iy) + \varepsilon_{k,x_1} \cdot y,
    \end{equation*}
    where
    \begin{equation} \label{eq def eps}
        \varepsilon_{k, x_1} = \begin{cases}
            -\frac{1}{2\pi} & \textrm{if } k=2 \textrm{ and } x_1 = 0, \\
            0 & \textrm{otherwise.}
        \end{cases}
    \end{equation}
\end{lemma}

\begin{proof}
    This was proved in~\cite[Lemma 60]{BZ23} except in the case $k=2$ and $x_1=0$, which we now treat.

    It follows from the definitions of the Eisenstein series $G^{(2)}_{(0,x_2)}$ and $H^{(2)}_{(0,x_2)}$ that they are continuous with respect to $x_2$ in the domain $x_2 \neq 0$. We may therefore assume that $x_2$ is $N$-torsion (possibly $x_2=0$). Let us first show the following discrete Fourier transform:
    \begin{equation} \label{eq H2 E2}
        H^{(2)}_{(0,x_2)}(\tau) = - N \sum_{c \in \Z/N\Z} e(-cx_2) 2_{(c/N, 0)}(N\tau).
    \end{equation}
    This can be checked using the $q$-expansion \eqref{eq Fourier kx}. For the positive powers of $q$, this is a direct computation. For the constant term, note that
    \begin{equation*}
    \hat{\zeta}(-x_2,s) = \sum_{n=1}^\infty  \frac{e(-nx_2)}{n^s} = \sum_{c \in \Z/N\Z} \sum_{\substack{n=1 \\ n \equiv c (N)}} \frac{e(-cx_2)}{n^s} = N^{-s} \sum_{c \in \Z/N\Z} e(-cx_2) \zeta\Bigl(\frac{c}{N},s\Bigr).
    \end{equation*}
    Therefore
    \begin{equation*}
        a_0(H^{(2)}_{(0,x_2)}) = \hat{\zeta}(-x_2,-1) = -N \sum_{c \in \Z/N\Z} e(-cx_2) a_0(2_{(c/N,0)}),
    \end{equation*}
    which proves \eqref{eq H2 E2}. We now use the transformation formula for $2_\bx$ in Lemma \ref{lem Ek modular}. Taking $\bx = (c/N,0)$, $\tau = iy/N$, $\gamma = (\begin{smallmatrix} 0 & -1 \\ 1 & 0 \end{smallmatrix})$, so that $\gamma\tau = -1/\tau = iN/y$, we have
    \begin{align*}
        2_{(c/N,0)}\left(\frac{iN}{y}\right) & = \left(\frac{iy}{N}\right)^2 2_{(c/N,0)\gamma}\left(\frac{iy}{N}\right) + \delta_{c=0} \times \frac{1}{2\pi i} \cdot \frac{iy}{N} \\
        & = -\frac{y^2}{N^2} 2_{(0,-c/N)}\left(\frac{iy}{N}\right) + \delta_{c=0} \times \frac{y}{2\pi N}
    \end{align*}
    Substituting into \eqref{eq H2 E2}, this gives
    \begin{equation*}
        H^{(2)}_{(0,x_2)}\left(\frac{i}{y}\right) = \frac{y^2}{N} \left(\sum_{c \in \Z/N\Z} e(-c x_2) \times 2_{(0,-c/N)}\left(\frac{iy}{N}\right)\right) - \frac{y}{2\pi}.
    \end{equation*}
    It remains to use the parity property $2_{(0,-c/N)} = 2_{(0,c/N)}$ and the discrete Fourier transform
    \begin{equation*}
        \sum_{c \in \Z/N\Z} e(-cx_2) 2_{(0, c/N)}(\tau) = - N G^{(2)}_{(0,x_2)}(N\tau),
    \end{equation*}
    again directly checked using the $q$-expansions in Definitions \ref{def kx} and \ref{def Gkx}.
\end{proof}

As a consequence of Lemma \ref{lem Hk transform}, we have the following expression for the value of the Mellin transform of the $G$-type series at negative integers.

\begin{lemma} \label{lem MG}
    Let $k \geqslant 1$ be an integer and $\bx = (x_1, x_2) \in (\R/\Z)^2$. For any integer $\ell \geqslant 2$, we have
    \begin{align*}
        \mathcal{M}(G^{(k)}_\bx, 1-\ell) & = i^{-k} (2\pi)^{-k-\ell+1} (k+\ell-2)! \\
        & \qquad \times \bigl(\hat{\zeta}(x_1, k+\ell-1) \hat{\zeta}(x_2, \ell)  + (-1)^k \hat{\zeta}(-x_1, k+\ell-1) \hat{\zeta}(-x_2, \ell)\bigr).
    \end{align*}
\end{lemma}

\begin{proof}
    We compute the Mellin transforms below using regularised integrals. By Lemma \ref{lem Hk transform}, we have
    \begin{align*}
        \mathcal{M}(G^{(k)}_\bx, s) & = \int_0^\infty G^{(k)}_\bx(iy) y^s \frac{dy}{y} \\
        & = \int_0^\infty H^{(k)}_\bx\Bigl(\frac{i}{y}\Bigr) (iy)^{-k} y^s \frac{dy}{y} - \varepsilon_{k, x_1} \int_0^\infty (iy)^{-k} y^{1+s} \frac{dy}{y}.
    \end{align*}
    The second integral vanishes since the generalised Mellin transform of a monomial in $y$ is zero. Therefore,
    \begin{equation*}
        \mathcal{M}(G^{(k)}_\bx, s) = i^{-k} \int_0^\infty H^{(k)}_\bx(iy) y^{k-s} \frac{dy}{y} = i^{-k} \mathcal{M}(H^{(k)}_\bx, k-s).
    \end{equation*}
    Using the $q$-expansion of $H^{(k)}_\bx$, we have
    \begin{align*}
        \mathcal{M}(H^{(k)}_\bx, s) & = (2\pi)^{-s} \Gamma(s) \sum_{m,n \geqslant 1} (e(mx_1+nx_2) + (-1)^k e(-mx_1-nx_2)) \frac{n^{k-1}}{(mn)^s} \\
        & = (2\pi)^{-s} \Gamma(s) \bigl(\hat{\zeta}(x_1, s) \hat{\zeta}(x_2, s-k+1) + (-1)^k \hat{\zeta}(-x_1, s) \hat{\zeta}(-x_2, s-k+1)\bigr).
    \end{align*}
    The result follows.
\end{proof}

To express the integral in \eqref{eq T1 1}, we proceed as in~\cite[(59)]{BZ23}, taking into account the correction term coming from Lemma \ref{lem Hk transform}. This gives
\begin{equation*}
\mathrm{Im}(T_1) = T'_1 + T'_2 + T'_3 + T'_4,
\end{equation*}
with $T'_1$, $T'_2$ and $T'_3$ as in~\cite[p.~31]{BZ23}, and the supplementary term $T'_4$, present only if $k=3$ and $u_1 = 0$, given by
\begin{equation} \label{eq Tprime 4}
    T'_4 = \frac{\varepsilon_{k-1, u_1}}{2} \mathcal{M}(G^{(\ell-1)}_{(v_1, -u_2)} - G^{(\ell-1)}_{(v_1, u_2)}, -1).
\end{equation}
The terms $T'_1$ and $T'_3$ contribute to the terms $T$ and $U$, respectively, in Theorem \ref{thm DEV}:
\begin{align*}
    T & = -\frac{1}{2\pi} T'_1 & U & = - \frac{1}{2\pi} T'_3.
\end{align*}
It therefore remains to show the following cancellation:
\begin{equation} \label{eq cancel}
    \mathrm{Im}(T_2) + \mathrm{Im}(T_3) + T'_2 + T'_4 = 0.
\end{equation}

The next computations, dealing with $T_2$, $T_3$, $T'_2$, $T'_4$, were performed in \cite[Section 8.4]{BZ23} only in the case where $k=2$ and the coordinates of $\bu$ and $\bv$ are non-zero. The general case presents no conceptual difficulty, as all these terms are given by Mellin transforms of single Eisenstein series. The Mellin transforms of the series $k_\bx$ and $G^{(k)}_\bx$ can be found in \cite[Lemma 41]{BZ23}.

\begin{itemize}

    \item
    \textbf{The term $T_2$}.
    
    \emph{Case $k=2$.} The term $\mathrm{Im}(T_2)$ was calculated in the case $v_2 \neq 0$ in \cite[bottom of p.~31]{BZ23}. In the case $v_2 = 0$, we have $T_2 \in \R$. Since $h(0)=0$, we have, in all cases,
    \begin{equation*}
        \mathrm{Im}(T_2) = -\frac{i\pi}{2} B_2(u_2) h(v_2) \lim_{s \to 0} \Gamma(s) \bigl( -\zeta(v_1, s-\ell+1) + (-1)^\ell \zeta(-v_1, s-\ell+1) \bigr)
    \end{equation*}

    \emph{Case $k \geqslant 3$.} Note that $\mathcal{M}(\tilde{E}^{(\ell)}_\bv, s) = \frac{2\pi}{s} \mathcal{M}(\ell_\bv,s+1)$ has no pole at $s = 1-k$, so
    \begin{equation*}
        T_2 = i^k \frac{B_k(u_2)}{k} \frac{2\pi}{1-k} \mathcal{M}(\ell_\bv, 2-k).
    \end{equation*}
    We now use the functional equation of the Mellin transform with respect to $y \to 1/y$. The transformation formula for the series $k_\bx$ in Lemma \ref{lem Ek modular} implies
    \begin{equation*}
        \mathcal{M}(\ell_{(v_1,v_2)}, s) = i^\ell \mathcal{M}(\ell_{(v_2,-v_1)}, \ell-s),
    \end{equation*}
    so that
    \begin{equation*}
        \mathcal{M}(\ell_\bv, 2-k) = i^\ell \mathcal{M}(\ell_{(v_2, -v_1)}, k+\ell-2) = \lambda i^\ell (-X_+ \bar{Y} + (-1)^{\ell+1} X_- Y),
    \end{equation*}
    where we have put $\lambda = (2\pi)^{-k-\ell+2} \Gamma(k+\ell-2)$, $X_{\pm} = \zeta(\pm v_2, k-1)$ and $Y = \hat{\zeta}(v_1, k+\ell-2)$. It follows that
    \begin{align*}
        \mathrm{Im}(T_2) & = \lambda \frac{2\pi}{1-k} \frac{B_k(u_2)}{k} \cdot \frac{1}{2i}(-i^{k+\ell} X_+ \bar{Y} - i^{k-\ell} X_- Y + i^{-k-\ell} X_+ Y + i^{-k+\ell} X_- \bar{Y}) \\
        & = \lambda \frac{2\pi}{1-k} \frac{B_k(u_2)}{k} \cdot \frac{i^{-k-\ell}}{2i} (X_+ + (-1)^{k+1} X_-)(Y + (-1)^{k+\ell+1} \bar{Y}).
    \end{align*}

    \item
    \textbf{The term $T_3$}. We have
    \begin{equation*}
        T_3 = - 2\pi \frac{B_\ell(v_1)}{\ell} \mathcal{M}^*(k_\bu, 2).
    \end{equation*}
    We only need the imaginary part of $T_3$. For $s \in \R$, we have by \cite[Lemma 41]{BZ23}
    \begin{equation*}
        \mathrm{Im}(\mathcal{M}(k_\bu, s)) = (2\pi)^{-s} \Gamma(s) \mathrm{Im}(\hat{\zeta}(u_2, s)) \bigl(-\zeta(u_1, s-k+1) + (-1)^k \zeta(-u_1, s-k+1)\bigr),
    \end{equation*}
    which has a finite limit as $s \to 2$. Using Lemma \ref{lem zeta}(1) in the case $k=2$ and Lemma \ref{lem zeta}(2) in the case $k \geqslant 3$, we arrive at
    \begin{equation*}
        \mathrm{Im}(T_3) = \begin{cases}
            - \frac{i}{2} \frac{B_\ell(v_1)}{\ell} \mathrm{Im}(\hat{\zeta}(u_2, 2)) h(u_1) & \textrm{if } k=2, \\
            - \frac{1}{2\pi} \frac{B_\ell(v_1)}{\ell} \mathrm{Im}(\hat{\zeta}(u_2, 2)) & \textrm{if } k=3 \textrm{ and } u_1 = 0, \\
            0 & \textrm{otherwise.}
        \end{cases}
    \end{equation*}

    \item \textbf{The term $T'_2$}.

    \emph{Case $k=2$.} By definition of $T'_2$, we have
    \begin{align*}
        T'_2 & = \frac{i^{-1}}{4} (h(u_1) + h(v_2)) \mathcal{M}(G^{(\ell-1)}_{(v_1, -u_2)}, -1) - \frac{i^{-1}}{4} (h(u_1) + h(-v_2)) \mathcal{M}(G^{(\ell-1)}_{(v_1, u_2)}, -1) \\
        & = A+B,
    \end{align*}
    with
    \begin{align*}
        A & = \frac{i}{4} h(u_1) \bigl(\mathcal{M}(G^{(\ell-1)}_{(v_1, u_2)}, -1) - \mathcal{M}(G^{(\ell-1)}_{(v_1, -u_2)}, -1)\bigr), \\
        B & = -\frac{i}{4} h(v_2) \bigl(\mathcal{M}(G^{(\ell-1)}_{(v_1, u_2)}, -1) + \mathcal{M}(G^{(\ell-1)}_{(v_1, -u_2)}, -1)\bigr).
    \end{align*}
    We deal with the term $A$ using Lemma \ref{lem MG}:
    \begin{align*}
        & \mathcal{M}(G^{(\ell-1)}_{(v_1, u_2)}, -1) - \mathcal{M}(G^{(\ell-1)}_{(v_1, -u_2)}, -1) \\
        & = i^{1-\ell} (2\pi)^{-\ell} (\ell-1)! \Bigl( \hat{\zeta}(v_1, \ell) \hat{\zeta}(u_2, 2) + (-1)^{\ell-1} \hat{\zeta}(-v_1, \ell) \hat{\zeta}(-u_2, 2) \\
        & \qquad - \hat{\zeta}(v_1, \ell) \hat{\zeta}(-u_2, 2) + (-1)^\ell \hat{\zeta}(-v_1, \ell) \hat{\zeta}(u_2, 2)\Bigr) \\
        & = i^{1-\ell} (2\pi)^{-\ell} (\ell-1)! \bigl(\hat{\zeta}(u_2, 2) - \hat{\zeta}(-u_2, 2)\bigr) \bigl(\hat{\zeta}(v_1, \ell) + (-1)^\ell \hat{\zeta}(-v_1, \ell)\bigr).
    \end{align*}
    We have $\hat{\zeta}(u_2, 2) - \hat{\zeta}(-u_2, 2) = 2i\, \mathrm{Im} \hat{\zeta}(u_2, 2)$ and, using Lemma \ref{lem zeta}(3),
    \begin{equation*}
        \hat{\zeta}(v_1, \ell) + (-1)^\ell \hat{\zeta}(-v_1, \ell) = -\frac{(2\pi i)^{\ell}}{\ell!} \, B_\ell(v_1).
    \end{equation*}
    This leads to $\mathrm{Im}(T_3) + A = 0$. For the term $B$, this time we use the formula for $\mathcal{M}(G^{(\ell-1)}_\bx, s)$ in \cite[Lemma 41, (20)]{BZ23}. We obtain
    \begin{align*}
        & \mathcal{M}(G^{(\ell-1)}_{(v_1, u_2)}, s) + \mathcal{M}(G^{(\ell-1)}_{(v_1, -u_2)}, s) \\
        & = (2\pi)^{-s} \Gamma(s) \bigl(\zeta(v_1, s-\ell+2) + (-1)^{\ell-1} \zeta(-v_1, s-\ell+2)\bigr) \bigl(\zeta(u_2, s) + \zeta(-u_2, s)\bigr).
    \end{align*}
    Taking the limit as $s \to -1$, and using Lemma \ref{lem zeta}(2), we get $B = -\mathrm{Im}(T_2)$.
    
    To sum up, we have
    \begin{equation*}
        \mathrm{Im}(T_2) + \mathrm{Im}(T_3) + T'_2 = 0 \qquad (k = 2).
    \end{equation*}
    
    \emph{Case $k \geqslant 3$.} We have
    \begin{equation*}
        T'_2 = \frac{i^{1-k}}{2} \bigl(a_0(H^{(k-1)}_{(u_1, v_2)}) \mathcal{M}(G^{(\ell-1)}_{(v_1, -u_2)}), 1-k) - a_0(H^{(k-1)}_{(u_1, -v_2)}) \mathcal{M}(G^{(\ell-1)}_{(v_1, u_2)}, 1-k)\bigr),
    \end{equation*}
    with
    \begin{align*}
        a_0(H^{(k-1)}_{(u_1, -v_2)}) & = (-1)^{k-1} \hat{\zeta}(v_2, 2-k), \\
        a_0(H^{(k-1)}_{(u_1, v_2)}) & = (-1)^{k-1} \hat{\zeta}(-v_2, 2-k) = \hat{\zeta}(v_2, 2-k),
    \end{align*}
    where for the last equality we used Lemma \ref{lem zeta}(5). It follows that
    \begin{equation} \label{eq Tprime2}
        T'_2 = \frac{i^{1-k}}{2} \hat{\zeta}(v_2, 2-k) \bigl(\mathcal{M}(G^{(\ell-1)}_{(v_1, -u_2)}, 1-k) + (-1)^k \mathcal{M}(G^{(\ell-1)}_{(v_1, u_2)}, 1-k)\bigr).
    \end{equation}
    By Lemma \ref{lem MG}, we have
    \begin{align*}
        \mathcal{M}(G^{(\ell-1)}_{(v_1, \pm u_2)}, 1-k) & = i^{1-\ell} \mathcal{M}(H^{(\ell-1)}_{(v_1, \pm u_2)}, k+\ell-2) \\
        & = i^{1-\ell} \lambda \bigl(\hat{\zeta}(\pm u_2, k) \, Y + (-1)^{\ell-1} \hat{\zeta}(\mp u_2, k) \, \bar{Y} \bigr).
    \end{align*}
    Inserting this into \eqref{eq Tprime2}, we get
    \begin{align}
        \nonumber
        T'_2 & = \frac{i^{2-k-\ell}}{2} \lambda \hat{\zeta}(v_2, 2-k) \Bigl(\hat{\zeta}(-u_2, k) \, Y + (-1)^{\ell-1} \hat{\zeta}(u_2, k) \, \bar{Y} \\
        \nonumber
        & \qquad \qquad \qquad \qquad \qquad \qquad + (-1)^k \bigl(\hat{\zeta}(u_2, k) \, Y + (-1)^{\ell-1} \hat{\zeta}(-u_2, k) \, \bar{Y}\bigr) \Bigr) \\
        \nonumber
        & = \frac{i^{2-k-\ell}}{2} \lambda \hat{\zeta}(v_2, 2-k) \bigl(Y + (-1)^{k+\ell-1} \bar{Y}\bigr) \bigl(\hat{\zeta}(-u_2, k) + (-1)^k \hat{\zeta}(u_2, k)\bigr) \\
        \label{eq Tprime2 2} & = \frac{i^{2-k-\ell}}{2} \lambda \hat{\zeta}(v_2, 2-k) \bigl(Y + (-1)^{k+\ell-1} \bar{Y}\bigr) (-1)^k \Bigl(- \frac{(2\pi i)^k}{k!} B_k(u_2)\Bigr),
    \end{align}
    where in the last step we used Lemma \ref{lem zeta}(3). Using Lemma \ref{lem zeta}(4), we can rewrite
    \begin{align*}
        \hat{\zeta}(v_2, 2-k) & = (2\pi)^{1-k} (k-2)! i^{k-1} \bigl( \zeta(v_2, k-1) + (-1)^{k+1} \zeta(-v_2, k-1)\bigr) \\
        & = (2\pi)^{1-k} (k-2)! i^{k-1} (X_+ + (-1)^{k+1} X_-).
    \end{align*}
    Substituting this into \eqref{eq Tprime2 2} and rearranging the factors, we finally obtain
    \begin{equation*}
        \mathrm{Im}(T_2) + T'_2 = 0 \qquad (k \geqslant 3).
    \end{equation*}

    \item \textbf{The term $T'_4$}. We assume $k = 3$ and $u_1 = 0$, as otherwise $T'_4 = 0$ by \eqref{eq Tprime 4} and \eqref{eq def eps}. By the computations in \cite[p.~32]{BZ23}, we have
    \begin{equation*}
        T'_4 = \frac{1}{2\pi} \frac{B_\ell(v_1)}{\ell} \mathrm{Im}(\hat{\zeta}(u_2, 2)) = - \mathrm{Im}(T_3).
    \end{equation*}
    
\end{itemize}
    
Gathering these computations, we see that in both cases $k=2$ and $k \geqslant 3$, we have the desired cancellation \eqref{eq cancel}. This finishes the proof of Theorem \ref{thm DEV}.
\end{proof}

We will use Theorem \ref{thm DEV} only in the following special case.

\begin{corollary} \label{cor DEV}
    Let $k,\ell \geqslant 2$ be integers, with $k$ even and $\ell$ odd. Let $\bu = (u_1, u_2)$, $\bv = (v_1, v_2)$ in $(\R/\Z)^2$, with $u_1, v_1 \in \{0, \tfrac12\}$ and $u_2, v_2 \neq 0$. Then
    \begin{equation} \label{eq cor DEV 1}
        \Lambda(k_\bu, \ell_\bv) = \frac{i}{2\pi} \mathcal{M}^*(G^{(k-1)}_{(u_1, v_2)} G^{(\ell-1)}_{(v_1, u_2)}, 0).
    \end{equation}
    Moreover, if $k \geqslant 4$, then
    \begin{equation} \label{eq cor DEV 2}
        \Lambda(k_\bzero, \ell_\bv) = \frac{i}{2\pi} \mathcal{M}^*(G^{(k-1)}_{(0, v_2)} G^{(\ell-1)}_{(v_1, 0)}, 0) - i \frac{B_{\ell-1}(v_1)}{\pi (\ell-1)} B_1(v_2) \zeta'(2-k).
    \end{equation}
\end{corollary}

\begin{proof}
    Note that $u_1 = -u_1$, $v_1 = -v_1$, that $B_\ell(v_1) = 0$ since $B_\ell(x)$ is odd. The $q$-expansion \eqref{eq Fourier kx} shows that $k_\bu$ (resp.~$\ell_\bv$) takes values in $\R$ (resp.~$i\R$) on the imaginary axis $\imaxis$. This implies that $\Lambda(k_\bu, \ell_\bv)$ is purely imaginary, so that $\Lambda(k_\bu, \ell_\bv) = i \, \mathrm{Im}(\Lambda(k_\bu, \ell_\bv))$. Furthermore, $a_0(G^{(\ell-1)}_{(v_1, -u_2)}) = a_0(G^{(\ell-1)}_{(v_1, u_2)}) = 0$, so that only $T$ occurs in Theorem \ref{thm DEV}. We also have $G^{(k-1)}_{-\bx} = -G^{(k-1)}_{\bx}$ since $k$ is even, and similarly $G^{(\ell-1)}_{-\bx} = G^{(\ell-1)}_{\bx}$. Then $T$ reduces to $\frac{1}{2\pi} \mathcal{M}^*(G^{(k-1)}_{(u_1, v_2)} G^{(\ell-1)}_{(v_1, u_2)}, 0)$. This implies \eqref{eq cor DEV 1}.

    In the case $k \geqslant 4$ and $\bu = \bzero$, the term $T$ is given by the same formula, but this time $U$ contributes:
    \begin{equation*}
        U = -\frac{1}{2\pi} a_0(G^{(\ell-1)}_{(v_1, 0)}) \mathcal{M}^*(G^{(k-1)}_{(0, v_2)}, 0) = \frac{B_{\ell-1}(v_1)}{2\pi (\ell-1)} \mathcal{M}^*(G^{(k-1)}_{(0, v_2)}, 0).
    \end{equation*}
    Using \cite[Lemma 41]{BZ23}, one shows that $\mathcal{M}(G^{(k-1)}_{(0,v_2)},s)$ is holomorphic at $s=0$, and we have
    \begin{equation} \label{eq M Gk 0}
        \mathcal{M}(G^{(k-1)}_{(0, v_2)}, 0) = \lim_{s \to 0} \Gamma(s) \zeta(s-k+2) (\zeta(v_2, s) - \zeta(-v_2, s)) = \zeta'(2-k) \cdot (-2 B_1(v_2)),
    \end{equation}
    where we used Lemma \ref{lem zeta}(2). This gives \eqref{eq cor DEV 2}.
\end{proof}

\section{Integrating the derivatives of \texorpdfstring{$R$}{R}} \label{sec integration}

Our final aim is to reduce the combination $R(\bx, \by, \bz)$ of triple Eisenstein values to the $L$-value of a single modular form. Combining the formula for the derivatives of $R$ in Theorem \ref{thm R deriv} and the Rogers--Zudilin method in Theorem \ref{thm DEV}, we already have an expression for these derivatives in terms of pairwise products of $G$-type Eisenstein series. It remains to integrate this expression. We follow the method in \cite[Section 9]{BZ23} but the computations are much more involved. Notably, we need to apply the Borisov--Gunnells relations for the $G$-type series in Theorem \ref{thm BG G} with the right parameters.

Our basic tool is the following differential rule for the $G$-type series (compare with \cite[Lemma 40]{BZ23}).

\begin{lemma} \label{lem G deriv}
    Let $k \geqslant 1$ be an integer, and let $\bx = (x_1, x_2) \in (\R/\Z)^2$. In the domain $x_2 \neq 0$, we have
    \begin{equation*}
        \frac{\partial}{\partial x_2} G^{(k)}_\bx(\tau) = 2\pi i\tau G^{(k+1)}_{\bx}(\tau),
    \end{equation*}
    except in the case $k=1$ and $x_1 = 0$, where we have
    \begin{equation*}
        \frac{\partial}{\partial x_2} G^{(1)}_{(0,x_2)}(\tau) = 2\pi i\tau G^{(2)}_{(0,x_2)}(\tau) - 1.
    \end{equation*}
\end{lemma}

\begin{proof}
    For $x_1 \neq 0$, this is \cite[Lemma 40]{BZ23}. If $x_1 = 0$, the proof of \cite[Lemma 40]{BZ23} carries over, except in the case $k = 1$, where the constant term $a_0(G^{(1)}_{(0,x_2)}) = -B_1(x_2)$ must be taken into account. Its $x_2$-derivative is $-1$, which gives the result.
\end{proof}

In the rest of this section, we assume that the first coordinates of $\bx, \by, \bz$ belong to $\{0, \tfrac12\}$. Since $x_1+y_1+z_1=0$ in $\R/\Z$, the triple $(x_1,y_1,z_1)$ can take four values: $(0,0,0)$, $(0,\tfrac12,\tfrac12)$, $(\tfrac12,\tfrac12,0)$ and $(\tfrac12,0,\tfrac12)$. Since $R(\bx,\by,\bz) = R(\bx,\bz,\by)$, it is sufficient to treat the first three cases. We also assume throughout the section that the second coordinates of $\bx,\by,\bz$ are restricted to the domain $x_2,y_2,z_2 \neq 0$.

Theorem \ref{thm R deriv} together with Corollary \ref{cor DEV} gives expressions of the following shape for the derivatives of $R$:
\begin{equation} \label{eq f5f3g5g3}
    \begin{split}
        \frac{\partial}{\partial x_2} R(\bx, \by, \bz) & = \frac{i}{2\pi} \mathcal{M}(f^{(5)}, 0) + \frac{i}{2\pi} \mathcal{M}(f^{(3)}, 0) + \frac{i}{2\pi} \lambda \zeta'(-2) \\
        \frac{\partial}{\partial y_2} R(\bx, \by, \bz) & = \frac{i}{2\pi} \mathcal{M}(g^{(5)}, 0) + \frac{i}{2\pi} \mathcal{M}(g^{(3)}, 0),
    \end{split}
\end{equation}
where $f^{(5)}, g^{(5)}$ (resp. $f^{(3)}, g^{(3)}$) are $\Q$-linear combinations of products of type $G^{(3)} G^{(2)}$ (resp. $G^{(1)} G^{(2)}$). The term $\lambda \zeta'(-2)$ comes from the terms of the form $\Lambda(4_\bzero, 3_\bv)$ in Theorem \ref{thm R deriv}. Explicitly, using \eqref{eq cor DEV 2},
\begin{equation} \label{eq lambda}
    \frac{i}{2\pi} \lambda \zeta'(-2) = - \Lambda(4_\bzero, 3_\by) - \Lambda(4_\bzero, 3_\bz) = \frac{i}{2\pi} (B_2(y_1) B_1(y_2) + B_2(z_1) B_1(z_2)) \zeta'(-2).
\end{equation}
The objects $f^{(k)}, g^{(k)}, \lambda$ depend on $\bx, \by, \bz$, but we omit this dependence to lighten the notation.

Some products in $f^{(5)}$ and $g^{(5)}$ can be easily integrated. For instance, thanks to Lemma \ref{lem G deriv},
\begin{equation} \label{eq G3G2}
    \begin{split}
    \mathcal{M}(G^{(3)}_{(0,x_2)} G^{(2)}_{(0,y_2)}, 0) & = \mathcal{M}\left((2\pi i\tau)^{-1} \frac{\partial}{\partial x_2} G^{(2)}_{(0,x_2)} G^{(2)}_{(0,y_2)}, 0\right) \\
    & = \frac{1}{2\pi i} \frac{\partial}{\partial x_2} \mathcal{M}(\tau^{-1} G^{(2)}_{(0,x_2)} G^{(2)}_{(0,y_2)}, 0) \\
    & = - \frac{1}{2\pi} \frac{\partial}{\partial x_2} \mathcal{M}(G^{(2)}_{(0,x_2)} G^{(2)}_{(0,y_2)}, -1),
    \end{split}
\end{equation}
where we used the identity
\begin{equation} \label{Mellin shift}
    \mathcal{M}(\tau^{-1} f(\tau), s) = -i \mathcal{M}(f, s-1).
\end{equation}
Note that if $x_2, y_2$ are $N$-torsion points, then the Mellin value above is $L'(F,-1)$, where $F$ is a quasi-modular form of weight $4$ and level $N$, which is our ultimate goal.

However, products like $G^{(3)}_{(0,x_2)} G^{(2)}_{(0,x_2)}$ or $G^{(3)}_{(0,x_2)} G^{(2)}_{(0,z_2)} = G^{(3)}_{(0,x_2)} G^{(2)}_{(0,-x_2-y_2)}$ cannot be integrated as in \eqref{eq G3G2}, since $x_2$ appears in both factors. To overcome this problem, we will use the Borisov--Gunnells relations for $G$-type series established in Section \ref{subsec BG Gtype}. The following instances in weights~3 and~5 were suggested by AI.

In weight $k=5$, take the polynomial $P = XY(X+Y)$. Note that $P(-X-Y, X) = P(Y, -X-Y) = P(X,Y)$, and in this case $\alpha_P = \beta_P = \gamma_P = \tfrac16$. For $t=t'=t''=0$, Theorem \ref{thm BG G} gives, for every $x, y \in \R/\Z$,
\begin{equation}
    \begin{split}
        \hat{\mathrm{BG}}^{(5)}_1(x,y) & := G^{(2)}_{(0,x)} \left(G^{(3)}_{(0,y)} + G^{(3)}_{(0,y-x)}\right) + G^{(2)}_{(0,y)} \left(G^{(3)}_{(0,x)} - G^{(3)}_{(0,y-x)}\right) - G^{(2)}_{(0,y-x)} \left(G^{(3)}_{(0,x)} + G^{(3)}_{(0,y)}\right) \\
        & \qquad + \tfrac16 \delta_{y=0} G^{(5)}_{(0,x)} + \tfrac16 \delta_{x=0} G^{(5)}_{(0,y)} - \tfrac16 \delta_{x=y} G^{(5)}_{(0,x)} \\
        & = 0.
    \end{split}    
\end{equation}
Taking $t=t'=\tfrac12$ and $t''=0$, we obtain
\begin{equation}
    \begin{split}
        \hat{\mathrm{BG}}^{(5)}_2(x,y) & := G^{(2)}_{(\tfrac12,x)} G^{(3)}_{(\tfrac12,y)} + G^{(2)}_{(\tfrac12,y)} G^{(3)}_{(\tfrac12,x)} + \left(G^{(2)}_{(0,x)} - G^{(2)}_{(0,y)}\right) G^{(3)}_{(\tfrac12,y-x)} - G^{(2)}_{(\tfrac12,y-x)} \left(G^{(3)}_{(0,x)} + G^{(3)}_{(0,y)}\right) \\
        & \qquad + \tfrac16 \delta_{y=0} G^{(5)}_{(\tfrac12,x)} + \tfrac16 \delta_{x=0} G^{(5)}_{(\tfrac12,y)} - \tfrac16 \delta_{x=y} G^{(5)}_{(0,x)} \\
        & = 0.
    \end{split}    
\end{equation}
Finally, in weight $k=3$, we take $P=X+Y$ and $t=t'=\tfrac12$, $t''=0$. We have $\alpha_P = \beta_P = -\tfrac12$, $\gamma_P = 1$ and Theorem \ref{thm BG G} gives, for every $x,y \in \R/\Z$,
\begin{equation}
    \begin{split}
    \hat{\mathrm{BG}}^{(3)}(x,y) & := G^{(1)}_{(\tfrac12, x)} G^{(2)}_{(\tfrac12, y)} + G^{(1)}_{(\tfrac12, y)} G^{(2)}_{(\tfrac12, x)} + G^{(1)}_{(\tfrac12, y-x)} (G^{(2)}_{(0,y)} - G^{(2)}_{(0,x)}) \\
    & \qquad - \tfrac12 \delta_{y=0} G^{(3)}_{(\tfrac12,x)} - \tfrac12 \delta_{x=0} G^{(3)}_{(\tfrac12, y)} - \delta_{x=y} G^{(3)}_{(0,x)} \\
    & = 0.
    \end{split}
\end{equation}

Proposition \ref{prop F4 der} below gives a primitive for the weight $5$ parts $f^{(5)}$ and $g^{(5)}$ in \eqref{eq f5f3g5g3}, up to single Eisenstein series $G^{(5)}$. According to Lemma \ref{lem G deriv}, this primitive should be a weight 4 object. An AI-assisted computation gives the following expression.

\begin{definition} \label{def F4}
    We define the weight $4$ object $F^{(4)}$ by
    \begin{align*}
        F^{(4)} & = \tfrac16 G^{(2)}_{(0,x_2)} G^{(2)}_{(x_1,0)} + \tfrac12 G^{(2)}_{(0,y_2)} G^{(2)}_{(y_1,0)} + \tfrac12 G^{(2)}_{(0,z_2)} G^{(2)}_{(z_1,0)} \\
        & \qquad + \tfrac76 G^{(2)}_{(x_1,y_2)} G^{(2)}_{(y_1,x_2)} + \tfrac76 G^{(2)}_{(x_1,z_2)} G^{(2)}_{(z_1,x_2)} - \tfrac56 G^{(2)}_{(y_1,z_2)} G^{(2)}_{(z_1,y_2)}.
    \end{align*}
\end{definition}

\begin{proposition} \label{prop F4 der}
    Let $(x_1, y_1, z_1)$ be any of the patterns $(0,0,0)$, $(0,\tfrac12,\tfrac12)$ or $(\tfrac12,\tfrac12,0)$. Then
    \begin{align}
        \label{eq F4 derx} (2\pi i \tau)^{-1} \frac{\partial}{\partial x_2} F^{(4)} & = f^{(5)} - \tfrac{1}{72} G^{(5)}_{(0,x_2)} - \tfrac{1}{12} G^{(5)}_{(0,y_2)} - \tfrac{1}{24} G^{(5)}_{(0,z_2)}, \\
        \label{eq F4 dery} (2\pi i \tau)^{-1} \frac{\partial}{\partial y_2} F^{(4)} & = g^{(5)} - \tfrac{1}{24} G^{(5)}_{(0,y_2)} + \tfrac{1}{24} G^{(5)}_{(0,z_2)}.
    \end{align}
\end{proposition}

\begin{proof}
    Let $A$ (resp. $B$) be the difference between the left-hand side and the right-hand side of \eqref{eq F4 derx} (resp. \eqref{eq F4 dery}). The proof consists in showing that $A$ and $B$ are linear combinations of the relations $\hat{\mathrm{BG}}^{(5)}_1$ and $\hat{\mathrm{BG}}^{(5)}_2$. An AI-assisted computation reveals the following expressions for $A$ and $B$:
    \begin{equation*}
        \begin{tabular}{ c | c }
        $(x_1,y_1,z_1)$ & $A$ \\ 
        \hline
        $(0,0,0)$ & $\tfrac{1}{12} \hat{\mathrm{BG}}^{(5)}_1(x_2,0) + \tfrac{1}{3} \hat{\mathrm{BG}}^{(5)}_1(x_2,-z_2) + \tfrac{1}{2} \hat{\mathrm{BG}}^{(5)}_1(y_2,0) + \tfrac{1}{4} \hat{\mathrm{BG}}^{(5)}_1(z_2,0)$ \\
        $(0,\tfrac12,\tfrac12)$ & $\tfrac{1}{12} \hat{\mathrm{BG}}^{(5)}_1(x_2,0) + \tfrac{1}{3} \hat{\mathrm{BG}}^{(5)}_2(z_2,-y_2) + \tfrac{1}{2} \hat{\mathrm{BG}}^{(5)}_2(-y_2,-y_2) + \tfrac{1}{4} \hat{\mathrm{BG}}^{(5)}_2(-z_2,-z_2)$ \\
        $(\tfrac12,\tfrac12,0)$ & $\tfrac{1}{4} \hat{\mathrm{BG}}^{(5)}_1(z_2,0) + \tfrac{1}{3} \hat{\mathrm{BG}}^{(5)}_2(y_2,-x_2) + \tfrac{1}{12} \hat{\mathrm{BG}}^{(5)}_2(-x_2,-x_2) + \tfrac{1}{2} \hat{\mathrm{BG}}^{(5)}_2(-y_2,-y_2)$
        \end{tabular}
    \end{equation*}
    \begin{equation*}
        \begin{tabular}{ c | c }
        $(x_1,y_1,z_1)$ & $B$ \\ 
        \hline
        $(0,0,0)$ & $\tfrac{2}{3} \hat{\mathrm{BG}}^{(5)}_1(x_2,-z_2) + \tfrac{1}{4} \hat{\mathrm{BG}}^{(5)}_1(y_2,0) + \tfrac{1}{4} \hat{\mathrm{BG}}^{(5)}_1(z_2,z_2)$ \\
        $(0,\tfrac12,\tfrac12)$ & $\tfrac{1}{4} \hat{\mathrm{BG}}^{(5)}_2(z_2,z_2) + \tfrac{2}{3} \hat{\mathrm{BG}}^{(5)}_2(z_2,-y_2) + \tfrac{1}{4} \hat{\mathrm{BG}}^{(5)}_2(-y_2,-y_2)$ \\
        $(\tfrac12,\tfrac12,0)$ & $\tfrac{1}{4} \hat{\mathrm{BG}}^{(5)}_1(z_2,z_2) + \tfrac{2}{3} \hat{\mathrm{BG}}^{(5)}_2(y_2,-x_2) + \tfrac{1}{4} \hat{\mathrm{BG}}^{(5)}_2(-y_2,-y_2)$
        \end{tabular}
    \end{equation*}
\end{proof}

We are now ready to integrate the terms $\mathcal{M}(f^{(5)},0)$ and $\mathcal{M}(g^{(5)},0)$ in \eqref{eq f5f3g5g3}.

\begin{definition} \label{def q5 Phi5}
    Define
    \begin{equation*}
        q_5 = -\tfrac{1}{18} B_2(x_2) - \tfrac{1}{12} B_1(x_2)(B_1(y_2) + B_1(z_2)) + \tfrac{1}{12} B_1(y_2) B_1(z_2)
    \end{equation*}
    and
    \begin{equation*}
        \Phi_5 = - \frac{1}{2\pi} \mathcal{M}(F^{(4)}, -1) + q_5 \cdot \zeta'(-4).
    \end{equation*}
\end{definition}

\begin{proposition} \label{int f5g5}
    Let $(x_1, y_1, z_1)$ be any of the patterns $(0,0,0)$, $(0,\tfrac12,\tfrac12)$ or $(\tfrac12,\tfrac12,0)$. Then
    \begin{equation*}
        \begin{cases}
            \displaystyle \frac{\partial}{\partial x_2} \Phi_5 = \mathcal{M}(f^{(5)},0), & \\
             \displaystyle \frac{\partial}{\partial y_2} \Phi_5 = \mathcal{M}(g^{(5)},0). &
        \end{cases}
    \end{equation*}
\end{proposition}

\begin{proof}
    By \eqref{eq F4 derx}, we have
    \begin{align*}
        \mathcal{M}^*(f^{(5)}, 0) & = \mathcal{M}^*\left((2\pi i\tau)^{-1} \frac{\partial}{\partial x_2} F^{(4)}, 0\right) + \tfrac{1}{72} \mathcal{M}(G^{(5)}_{(0,x_2)}, 0) + \tfrac{1}{12} \mathcal{M}(G^{(5)}_{(0,y_2)}, 0) + \tfrac{1}{24} \mathcal{M}(G^{(5)}_{(0,z_2)}, 0) \\
        & = -\frac{1}{2\pi} \frac{\partial}{\partial x_2} \mathcal{M}(F^{(4)},-1) + \left(-\tfrac{1}{36} B_1(x_2) - \tfrac{1}{6} B_1(y_2) - \tfrac{1}{12} B_1(z_2)\right) \zeta'(-4),
    \end{align*}
    where we used \eqref{Mellin shift} and \eqref{eq M Gk 0}. Moreover, we directly compute, with the relation $B'_2(x) = 2 B_1(x)$,
    \begin{equation*}
        \frac{\partial}{\partial x_2} q_5 = -\tfrac{1}{36} B_1(x_2) - \tfrac{1}{6} B_1(y_2) - \tfrac{1}{12} B_1(z_2).
    \end{equation*}
    This shows the first identity of the proposition. The second one is proved similarly.
\end{proof}

We have similar results for the weight $3$ parts $f^{(3)}$ and $g^{(3)}$, and their Mellin transforms in \eqref{eq f5f3g5g3}. But this time, we have to distinguish the cases according to $(x_1,y_1,z_1)$, and there are additional correction terms of type $G^{(1)}$, coming from the exceptional case in Lemma \ref{lem G deriv}.

\begin{definition} \label{def F2}
    We define the weight 2 object $F^{(2)}$ by
    \begin{equation*}
        F^{(2)} =
        \begin{cases}
        \tfrac{1}{12} \left((G^{(1)}_{(0,x_2)})^2 - G^{(1)}_{(0,x_2)} G^{(1)}_{(0,y_2)} - G^{(1)}_{(0,x_2)} G^{(1)}_{(0,z_2)} - G^{(1)}_{(0,y_2)} G^{(1)}_{(0,z_2)} \right) & \textrm{if } (x_1,y_1,z_1) = (0,0,0), \\
        -\tfrac{1}{24} \left((G^{(1)}_{(0,x_2)})^2 + 5 G^{(1)}_{(\tfrac12,x_2)} G^{(1)}_{(0,y_2)} + 5 G^{(1)}_{(\tfrac12,x_2)} G^{(1)}_{(0,z_2)} + 5 G^{(1)}_{(\tfrac12,y_2)} G^{(1)}_{(\tfrac12,z_2)} \right) & \textrm{if } (x_1,y_1,z_1) = (0,\tfrac12,\tfrac12), \\
        \tfrac{1}{24} \left(G^{(1)}_{(\tfrac12,x_2)} G^{(1)}_{(\tfrac12,y_2)} + G^{(1)}_{(0,x_2)} G^{(1)}_{(\tfrac12,z_2)} + G^{(1)}_{(0,y_2)} G^{(1)}_{(\tfrac12,z_2)} \right) & \textrm{if } (x_1,y_1,z_1) = (\tfrac12,\tfrac12,0).
        \end{cases}
    \end{equation*}
\end{definition}

\begin{proposition} \label{prop F2 der}

    \begin{itemize}
    \item
    For $(x_1, y_1, z_1) = (0,0,0)$, we have
    \begin{equation*}
        \begin{cases}
        \displaystyle (2\pi i \tau)^{-1} \frac{\partial}{\partial x_2} F^{(2)} = f^{(3)} + (2\pi i \tau)^{-1} \cdot \tfrac{1}{12}(G^{(1)}_{(0,z_2)} - 3 G^{(1)}_{(0,x_2)}), & \\
        \displaystyle (2\pi i \tau)^{-1} \frac{\partial}{\partial y_2} F^{(2)} = g^{(3)} + (2\pi i \tau)^{-1} \cdot \tfrac{1}{12}(G^{(1)}_{(0,z_2)} - G^{(1)}_{(0,y_2)}). &
        \end{cases}
    \end{equation*}
    \item
    For $(x_1, y_1, z_1) = (0,\tfrac12,\tfrac12)$, we have
    \begin{equation*}
        \begin{cases}
    \displaystyle (2\pi i \tau)^{-1} \frac{\partial}{\partial x_2} F^{(2)} = f^{(3)} + (2\pi i \tau)^{-1} \cdot \tfrac{1}{24} (2 G^{(1)}_{(0,x_2)} - 5 G^{(1)}_{(\tfrac12,x_2)}), & \\
        \displaystyle (2\pi i \tau)^{-1} \frac{\partial}{\partial y_2} F^{(2)} = g^{(3)}. &
        \end{cases}
    \end{equation*}
    \item
    For $(x_1, y_1, z_1) = (\tfrac12, \tfrac12, 0)$, we have
    \begin{equation*}
        \begin{cases}
        \displaystyle (2\pi i \tau)^{-1} \frac{\partial}{\partial x_2} F^{(2)} = f^{(3)} - \tfrac{1}{12} G^{(3)}_{(0,x_2)} - (2\pi i \tau)^{-1} \cdot \tfrac{1}{24} G^{(1)}_{(\tfrac12,z_2)}, & \\
        \displaystyle (2\pi i \tau)^{-1} \frac{\partial}{\partial y_2} F^{(2)} = g^{(3)} - \tfrac18 G^{(3)}_{(0,x_2)} - (2\pi i \tau)^{-1} \cdot \tfrac{1}{24} G^{(1)}_{(\tfrac12,z_2)}. &
        \end{cases}
    \end{equation*}
    \end{itemize}
\end{proposition}

\begin{proof}
    The proof is similar to that of Proposition \ref{prop F4 der}, using this time the relations $\hat{\mathrm{BG}}^{(3)}(x,y)$. Let $A$ (resp. $B$) be the difference between the left-hand side and the right-hand side of the relation to be proved for the $x_2$-derivative (resp. $y_2$-derivative). Then we have the following expressions:
    \begin{equation*}
        \begin{tabular}{ c | c }
        $(x_1,y_1,z_1)$ & $A$ \\ 
        \hline
        $(0,0,0)$ & $0$ \\
        $(0,\tfrac12,\tfrac12)$ & $\tfrac{1}{8} \hat{\mathrm{BG}}^{(3)}(y_2,-z_2)$ \\
        $(\tfrac12,\tfrac12,0)$ & $\tfrac{1}{8} \hat{\mathrm{BG}}^{(3)}(x_2,-y_2) + \tfrac{1}{12} \hat{\mathrm{BG}}^{(3)}(-x_2,-x_2)$
        \end{tabular}
    \end{equation*}
    \begin{equation*}
        \begin{tabular}{ c | c }
        $(x_1,y_1,z_1)$ & $B$ \\ 
        \hline
        $(0,0,0)$ & $0$ \\
        $(0,\tfrac12,\tfrac12)$ & $\tfrac{1}{4} \hat{\mathrm{BG}}^{(3)}(y_2,-z_2)$ \\
        $(\tfrac12,\tfrac12,0)$ & $\tfrac{1}{8} \hat{\mathrm{BG}}^{(3)}(x_2,-y_2) + \tfrac{1}{8} \hat{\mathrm{BG}}^{(3)}(-x_2,-x_2)$
        \end{tabular}
    \end{equation*}
\end{proof}

Proposition \ref{prop F2 der} allows us to integrate the terms $\mathcal{M}(f^{(3)},0) + \lambda \zeta'(-2)$ and $\mathcal{M}(g^{(3)},0)$ in \eqref{eq f5f3g5g3}.

\begin{definition}
    Define the Clausen functions
    \begin{equation*}
        \begin{split}
            \CL_2(x) & = \mathrm{Im}(\hat{\zeta}(x,2)) = \sum_{n=1}^\infty \frac{\sin(2\pi nx)}{n^2} \\
            \CL_3(x) & = \mathrm{Re}(\hat{\zeta}(x,3)) = \sum_{n=1}^\infty \frac{\cos(2\pi nx)}{n^3}
        \end{split} \qquad (x \in \R/\Z).
    \end{equation*}
\end{definition}

Note the differential relation $\CL'_3(x) = -2\pi \CL_2(x)$.

\begin{lemma} \label{lem Cl}
    For $x \in \R/\Z$, we have
    \begin{align*}
        \mathcal{M}\left(G^{(1)}_{(0,x)}, -1\right) & = \tfrac{1}{12} \CL_2(x), \\
        \mathcal{M}\left(G^{(1)}_{(1/2,x)}, -1\right) & = -\tfrac{1}{24} \CL_2(x).
    \end{align*}
\end{lemma}

\begin{proof}
    Let $x_1 \in \{0, \tfrac12\}$. Note that $-x_1=x_1$ in $\R/\Z$. Using Lemma \ref{lem MG} with $k=1$, $\bx = (x_1,x)$ and $\ell=2$, we have
    \begin{align*}
        \mathcal{M}(G^{(1)}_\bx, -1) & = -i (2\pi)^{-2} \hat{\zeta}(x_1,2) (\hat{\zeta}(x,2) - \hat{\zeta}(-x,2)) \\
        & = -\frac{i}{4\pi^2} \hat{\zeta}(x_1,2) \times 2i \CL_2(x).
    \end{align*}
    In the case $x_1=0$, we have $\hat{\zeta}(0,2) = \zeta(2) = \frac{\pi^2}{6}$. In the case $x_1 = \tfrac12$, Lemma \ref{lem zeta}(3) applied with $x=\tfrac12$ and $n=2$ gives $2\hat{\zeta}(\tfrac12, 2) = 2\pi^2 B_2(\tfrac12) = -\frac{\pi^2}{6}$. This implies the desired identities.
\end{proof}

\begin{definition} \label{def q3 r3}
    Define
    \begin{equation*}
        q_3 = \begin{cases}
            -\tfrac{1}{12} (B_2(y_2) + B_2(z_2) + 2 B_1(y_2) B_1(z_2)) & \textrm{if } (x_1,y_1,z_1) = (0,0,0), \\
            \tfrac{1}{24} (B_2(y_2) + B_2(z_2) + 2 B_1(y_2) B_1(z_2)) & \textrm{if } (x_1,y_1,z_1) = (0,\tfrac12,\tfrac12), \\
            - \tfrac{1}{12} B_1(x_2) (B_1(y_2) - 2 B_1(z_2)) & \textrm{if } (x_1,y_1,z_1) = (\tfrac12,\tfrac12,0).
        \end{cases}
    \end{equation*}
    and
    \begin{equation*}
        r_3 = \begin{cases} \tfrac{1}{576} (3 \CL_3(x_2) + \CL_3(y_2) + \CL_3(z_2)) & \textrm{if } (x_1,y_1,z_1) = (0,0,0), \\
        - \tfrac{1}{256} \CL_3(x_2) & \textrm{if } (x_1,y_1,z_1) = (0,\tfrac12,\tfrac12), \\
        \tfrac{1}{2304} \CL_3(z_2) & \textrm{if } (x_1,y_1,z_1) = (\tfrac12,\tfrac12,0).
        \end{cases}
    \end{equation*}
    Finally, define
    \begin{equation*}
        \Phi_3 = - \frac{1}{2\pi} \mathcal{M}(F^{(2)},-1) + q_3 \cdot \zeta'(-2) + \frac{1}{\pi^2} r_3.
    \end{equation*}
\end{definition}

\begin{proposition} \label{int f3g3}
    Let $(x_1, y_1, z_1)$ be any of the patterns $(0,0,0)$, $(0,\tfrac12,\tfrac12)$ or $(\tfrac12,\tfrac12,0)$. Then
    \begin{equation*}
        \begin{cases}
            \displaystyle \frac{\partial}{\partial x_2} \Phi_3 = \mathcal{M}(f^{(3)},0) + \lambda \zeta'(-2), & \\
             \displaystyle \frac{\partial}{\partial y_2} \Phi_3 = \mathcal{M}(g^{(3)},0). &
        \end{cases}
    \end{equation*}
\end{proposition}

\begin{proof}
    We prove the first identity in the case $(x_1,y_1,z_1)=(\tfrac12,\tfrac12,0)$, as the other cases are similar. By Proposition \ref{prop F2 der}, we have
    \begin{align*}
        \mathcal{M}^*(f^{(3)}, 0) & = \mathcal{M}^*\left((2\pi i\tau)^{-1} \frac{\partial}{\partial x_2} F^{(2)}, 0\right) + \tfrac{1}{12} \mathcal{M}(G^{(3)}_{(0,x_2)}, 0) + \tfrac{1}{24} \mathcal{M}\left((2\pi i \tau)^{-1} G^{(1)}_{(1/2,z_2)}, 0\right) \\
        & = -\frac{1}{2\pi} \frac{\partial}{\partial x_2} \mathcal{M}(F^{(2)},-1) - \tfrac{1}{6} B_1(x_2) \zeta'(-2) - \frac{1}{48\pi} \mathcal{M}\left(G^{(1)}_{(1/2,z_2)}, -1\right) \\
        & = -\frac{1}{2\pi} \frac{\partial}{\partial x_2} \mathcal{M}(F^{(2)},-1) - \tfrac{1}{6} B_1(x_2) \zeta'(-2) + \frac{1}{1152\pi} \CL_2(z_2),
    \end{align*}
    where we used \eqref{Mellin shift}, \eqref{eq M Gk 0} and Lemma \ref{lem Cl}. Moreover, by \eqref{eq lambda}, we have
    \begin{equation*}
        \lambda \zeta'(-2) = (-\tfrac{1}{12} B_1(y_2) + \tfrac16 B_1(z_2)) \zeta'(-2).
    \end{equation*}
    
    On the other hand, we directly compute
    \begin{equation*}
        \begin{split}
        \frac{\partial}{\partial x_2} q_3 & = -\tfrac16 B_1(x_2) - \tfrac{1}{12} B_1(y_2) + \tfrac16 B_1(z_2), \\
        \frac{\partial}{\partial x_2} r_3 & = \tfrac{\pi}{1152} \CL_2(z_2).
        \end{split}
    \end{equation*}
    Collecting terms gives the desired identity.
\end{proof}

We may finally state the main result of this section. It expresses $R(\bx, \by, \bz)$ in terms of $L$-values, $\zeta(5)$, $\zeta(3)$ and Clausen $\CL_3$-values, up to an indeterminate integration constant. Note that by the functional equation of the Riemann zeta function, $\zeta'(-4) = \tfrac34 \zeta(5)/\pi^4$ and $\zeta'(-2) = -\tfrac14 \zeta(3)/\pi^2$.

\begin{theorem} \label{thm R Lvalue}
    Let $\bx = (x_1,x_2)$, $\by = (y_1,y_2)$, $\bz = (z_1,z_2)$ in $(\R/\Z)^2$, with
    \begin{equation*}
        (x_1,y_1,z_1) \in \{(0,0,0), (0,\tfrac12,\tfrac12), (\tfrac12,\tfrac12,0)\}.
    \end{equation*}
    There exists a constant $\kappa = \kappa_{x_1,y_1,z_1}$ such that for every $x_2,y_2,z_2 \in (\R/\Z) \setminus \{0\}$ with $x_2+y_2+z_2=0$, we have
    \begin{equation} \label{eq R Lvalue}
        R(\bx,\by,\bz) = -\frac{i}{4\pi^2} \left(\mathcal{M}(F^{(4)},-1) + \mathcal{M}(F^{(2)},-1)\right) + \frac{i}{2\pi} q_5 \cdot \zeta'(-4) + \frac{i}{2\pi}(q_3 + \kappa) \cdot \zeta'(-2) + \frac{i}{2\pi^3} r_3,
    \end{equation}
    where $F^{(4)}$, $F^{(2)}$, $q_5$, $q_3$ and $r_3$ are given in Definitions \ref{def F4}, \ref{def F2}, \ref{def q5 Phi5}, \ref{def q3 r3}.
\end{theorem}

\begin{remark}
    The integration constants $\kappa_{x_1,y_1,z_1}$ will be determined later (see Theorem \ref{thm constants}).
\end{remark}

\begin{proof}
    Let $(x_1,y_1,z_1)$ be fixed. The domain $\{x_2+y_2+z_2 = 0 : x_2,y_2,z_2 \neq 0\}$ has two connected components, as depicted in Figure \ref{fig:domain}.
    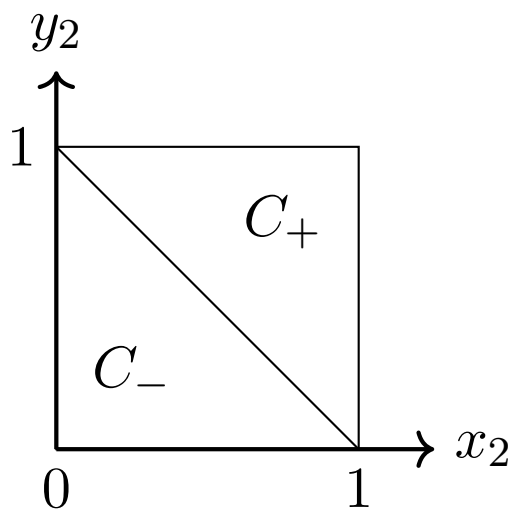
\begin{figure}[ht]
        \centering
        \begin{tikzpicture}
            \draw [thick, ->] (0,0) -- (2.5,0);
            \draw [thick, ->] (0,0) -- (0,2.5);
            \draw (0,2) rectangle (2,0);
            \draw (0,2)--(2,0);
            \draw (2.5,0) node[right] {$x_2$};
            \draw (0,2.5) node[above] {$y_2$};
            \draw (0,0) node[left, below] {$0$};
            \draw (2,0) node[below] {$1$};
            \draw (0,2) node[left] {$1$};
            \draw (0.5,0.5) node {$C_-$};
            \draw (1.5,1.5) node {$C_+$};
        \end{tikzpicture}
        \caption{The domain $x_2+y_2+z_2 = 0$, $x_2,y_2,z_2 \neq 0$}
        \label{fig:domain}
    \end{figure}
    Using representatives of $x_2,y_2$ in $]0,1[$, the connected components are $C_- : 0 < x_2 + y_2 < 1$ and $C_+ : 1 < x_2 + y_2 < 2$. By \eqref{eq f5f3g5g3} and Propositions \ref{int f5g5} and \ref{int f3g3}, the desired formula holds on each component, with possibly different integration constants $\kappa_-$ and $\kappa_+$. Now consider the involution $\sigma\colon (\bx,\by,\bz) \mapsto (-\bx,-\by,-\bz)$. It fixes $x_1,y_1,z_1$ and permutes $C_-$ and $C_+$. Since $2_{-\bx} = 2_\bx$ and $3_{-\bx} = - 3_\bx$, we have $R(-\bx,-\by,-\bz) = R(\bx, \by, \bz)$. The involution $\sigma$ also fixes $F^{(4)}$, $F^{(2)}$, $q_5$, $q_3$ and $r_3$. It follows that $\kappa_- = \kappa_+$.
\end{proof}

\section{The integration constants} \label{sec int constants}

Theorem \ref{thm R Lvalue} involves three unknown integration constants. AI suggested using distribution relations for Eisenstein series to determine these constants. The strategy is to find exact linear relations between the values $R(\bx,\by,\bz)$ in level $6$. It turns out that there are three such relations, and that they will suffice to pin down the constants. The result is given in Theorem \ref{thm constants}.

\begin{lemma}[Distribution relations] \label{lem distrib}
    Let $k \geqslant 1$ and $m \geqslant 1$ be integers. For any $\bx \in (\R/\Z)^2$, we have
    \begin{equation} \label{eq distrib}
        \sum_{\substack{\by \in (\R/\Z)^2 \\ m\by = \bx}} k_\by = m^{2-k} k_\bx.
    \end{equation}
\end{lemma}

\begin{proof}
    This can be checked using the $q$-expansion \eqref{eq Fourier kx} of $k_\bx$. For the positive powers of $q$, this is a direct computation. Let us check the constant terms. Assume $k \geqslant 2$. Fix $\by_0 = (y_1,y_2)$ such that $m\by_0 = \bx$, with $0 \leqslant y_1 < 1/m$. Then
    \begin{align*}
        \sum_{m\by=\bx} a_0(k_\by) = m \sum_{h=0}^{m-1} \frac{\tilde{B}_k(y_1 + h/m)}{k} = \frac{m}{k} m^{1-k} \tilde{B}_k(my_1) = m^{2-k} a_0(k_\bx).
    \end{align*}
    Here we used the distribution relations for the Bernoulli polynomials, which follow from their definition with the generating function
    \begin{equation*}
        \frac{t e^{tX}}{e^t-1} = \sum_{k=0}^\infty \tilde{B}_k(X) \frac{t^k}{k!}.
    \end{equation*}
    Finally, assume $k=1$. In the case $x_1 \neq 0$, the computation is the same. In the case $x_1=0$, it follows from the fact that the function $h$ satisfies the distribution relation
    \begin{equation*}
        \sum_{\substack{y \in \R/\Z \\ my=x}} h(y) = m h(x) \qquad (x \in \R/\Z),
    \end{equation*}
    which can in turn be proved using Lemma \ref{lem zeta}(1).
\end{proof}

From now on, we will work in level $N=6$, so that $k_{(x_1,x_2)}$ means $k_{(\tfrac{x_1}{6},\tfrac{x_2}{6})}$.

\begin{corollary} \label{cor distrib}
    We have the relations
    \begin{equation*}
        \begin{split}
            & 2_{(3,2)} = -2_{(0,1)} - 2_{(3,1)}, \\
            & 3_{(3,2)} = 3_{(0,1)} + 3_{(3,1)} - \tfrac32 \cdot 3_{(0,2)}.
        \end{split}
    \end{equation*}
\end{corollary}

\begin{proof}
    This follows from taking $k \in \{2,3\}$, $m=2$ and $\bx = (0,2)$ in Lemma \ref{lem distrib}, using also the parity relation $k_{-\by} = (-1)^k k_\by$.
\end{proof}

The above distribution relations produce linear relations between the values $R(\bx,\by,\bz)$. The arguments $\bx,\by,\bz$ are taken in the set $\{0,3\} \times \{1,\ldots,5\} \subset (\Z/6\Z)^2$, and we also assume $\bx+\by+\bz = \bzero$. There are $80$ such triples $t = (\bx,\by,\bz)$. The parity relations $2_{-\bx} = 2_\bx$ and $3_{-\bx} = - 3_\bx$, and the symmetry $R(\bx,\bz,\by) = R(\bx, \by, \bz)$, give a $58$-dimensional subspace of relations between the values $R(t)$. An AI-assisted computation shows that the distribution relations provide three genuinely new relations between these values.

\begin{proposition} \label{pro relations R}
    The values $R(t)$ satisfy the following integral linear relations: for each $1 \leqslant j \leqslant 3$, we have $\sum_t \lambda_j(t) R(t) = 0$, where the coefficients $\lambda_j(t)$ are given by
    \begin{center}
\begin{tabular}{c|ccc}
\multicolumn{4}{c}{Relation 1} \\ $\lambda_1(t)$ & $\bx$ & $\by$ & $\bz$ \\\hline
1 & $(0,1)$ & $(0,1)$ & $(0,4)$\\
-2 & $(0,1)$ & $(0,2)$ & $(0,3)$\\
-2 & $(0,3)$ & $(0,1)$ & $(0,2)$\\
2 & $(0,1)$ & $(3,1)$ & $(3,4)$\\
2 & $(0,1)$ & $(3,2)$ & $(3,3)$\\
-4 & $(0,3)$ & $(3,1)$ & $(3,2)$\\
-2 & $(3,1)$ & $(0,1)$ & $(3,4)$\\
2 & $(3,1)$ & $(0,2)$ & $(3,3)$\\
-2 & $(3,1)$ & $(0,3)$ & $(3,2)$\\
-1 & $(3,1)$ & $(0,4)$ & $(3,1)$\\
2 & $(3,2)$ & $(0,1)$ & $(3,3)$\\
-2 & $(3,2)$ & $(0,3)$ & $(3,1)$\\
4 & $(3,3)$ & $(0,1)$ & $(3,2)$\\
2 & $(3,3)$ & $(0,2)$ & $(3,1)$\\
\end{tabular}\qquad
\begin{tabular}{c|ccc}
\multicolumn{4}{c}{Relation 2}\\ $\lambda_2(t)$ & $\bx$ & $\by$ & $\bz$ \\\hline
4 & $(0,1)$ & $(0,1)$ & $(0,4)$\\
12 & $(0,2)$ & $(0,2)$ & $(0,2)$\\
4 & $(0,2)$ & $(0,5)$ & $(0,5)$\\
-2 & $(0,1)$ & $(3,1)$ & $(3,4)$\\
-6 & $(0,1)$ & $(3,2)$ & $(3,3)$\\
4 & $(0,2)$ & $(3,2)$ & $(3,2)$\\
4 & $(0,2)$ & $(3,5)$ & $(3,5)$\\
4 & $(3,1)$ & $(0,1)$ & $(3,4)$\\
-6 & $(3,1)$ & $(0,2)$ & $(3,3)$\\
7 & $(3,1)$ & $(0,4)$ & $(3,1)$\\
-6 & $(3,2)$ & $(0,1)$ & $(3,3)$\\
4 & $(3,2)$ & $(0,2)$ & $(3,2)$\\
-2 & $(3,2)$ & $(0,5)$ & $(3,5)$\\
-12 & $(3,3)$ & $(0,1)$ & $(3,2)$\\
-6 & $(3,3)$ & $(0,2)$ & $(3,1)$\\
\end{tabular}\qquad
\begin{tabular}{c|ccc}
\multicolumn{4}{c}{Relation 3}\\ $\lambda_3(t)$ & $\bx$ & $\by$ & $\bz$\\\hline
11 & $(0,1)$ & $(0,1)$ & $(0,4)$\\
2 & $(0,1)$ & $(0,2)$ & $(0,3)$\\
24 & $(0,2)$ & $(0,1)$ & $(0,3)$\\
12 & $(0,2)$ & $(0,5)$ & $(0,5)$\\
26 & $(0,3)$ & $(0,1)$ & $(0,2)$\\
-12 & $(0,1)$ & $(3,2)$ & $(3,3)$\\
24 & $(0,2)$ & $(3,1)$ & $(3,3)$\\
12 & $(0,2)$ & $(3,5)$ & $(3,5)$\\
-2 & $(0,3)$ & $(3,1)$ & $(3,2)$\\
12 & $(3,1)$ & $(0,1)$ & $(3,4)$\\
-10 & $(3,1)$ & $(0,2)$ & $(3,3)$\\
17 & $(3,1)$ & $(0,4)$ & $(3,1)$\\
-14 & $(3,2)$ & $(0,1)$ & $(3,3)$\\
-2 & $(3,2)$ & $(0,3)$ & $(3,1)$\\
-16 & $(3,2)$ & $(0,5)$ & $(3,5)$\\
-26 & $(3,3)$ & $(0,1)$ & $(3,2)$\\
14 & $(3,3)$ & $(0,2)$ & $(3,1)$\\
\end{tabular}
\end{center}
\end{proposition}

\begin{proof}
    By definition, each value $R(t)$ is a linear combination of triple Eisenstein values $\Lambda(2_\ba, 3_\bb, 3_\bc)$, where the first coordinates of $\ba,\bb,\bc$ are in $\{0,3\}$ and the second coordinates are in $\{1,\ldots,5\}$. Using parity, we may assume $\ba \in \{0,3\} \times \{1,2,3\}$ and $\bb, \bc \in \{0,3\} \times \{1,2\}$. For each $j$, we may thus express $\sum_t \lambda_j(t) R(t)$ as a linear combination of such triple Eisenstein values. Replacing the series~$2_{(3,2)}$ and~$3_{(3,2)}$ with their expressions from Corollary \ref{cor distrib}, we find exactly $\sum_t \lambda_j(t) R(t) = 0$.
\end{proof}

Each relation in Proposition \ref{pro relations R} produces an equation satisfied by the three constants $\kappa_{x_1,y_1,z_1}$ in Theorem \ref{thm R Lvalue}. As we will see, these equations suffice to determine the constants. In order to make the equations explicit, we need to compute all the terms in that theorem.

Let us introduce some notation. Given a triple $t = (\bx,\by,\bz)$ as in Theorem \ref{thm R Lvalue}, let $S(t)$ denote the right-hand side of \eqref{eq R Lvalue} without the integration constant $\kappa$. For each $1 \leqslant j \leqslant 3$, we will compute
\begin{equation*}
    S_j = \sum_t \lambda_j(t) S(t).
\end{equation*}
Denote by $F^{(4)}(t)$, $F^{(2)}(t)$, $q_5(t)$, $q_3(t)$ and $r_3(t)$ the quantities involved in the expression of $R(t)$. For each $1 \leqslant j \leqslant 3$, we write
\begin{align*}
    F^{(4)}_j & = \sum_t \lambda_j(t) F^{(4)}(t) & F^{(2)}_j & = \sum_t \lambda_j(t) F^{(2)}(t) \\
    q_{5,j} & = \sum_t \lambda_j(t) q_5(t) & q_{3,j} & = \sum_t \lambda_j(t) q_3(t) & r_{3,j} & = \sum_t \lambda_j(t) r_3(t).
\end{align*}

The quantities $q_{5,j}$ and $q_{3,j}$ are rational numbers and can be computed directly. Also, each $r_{3,j}$ is an explicit linear combination of values of the Clausen function $\CL_3$ at integer multiples of $\tfrac16$. These can also be computed as follows.

\begin{lemma} \label{lem Cl3}
    We have $\CL_3(\tfrac12) = -\tfrac34 \zeta(3)$, $\CL_3(\tfrac13) = \CL_3(\tfrac23) = -\tfrac49 \zeta(3)$ and $\CL_3(\tfrac16) = \CL_3(\tfrac56) = \tfrac13 \zeta(3)$.
\end{lemma}

\begin{proof}
    One checks, directly from the definition \eqref{eq def zeta}, the following $m$-distribution relations for the periodic zeta function:
    \begin{equation} \label{eq zeta distrib}
        \sum_{\substack{y \in \R/\Z \\ my = x}} \hat{\zeta}(y,s) = m^{1-s} \hat{\zeta}(x,s) \qquad (m \geqslant 1, \; x \in \R/\Z).
    \end{equation}
    For $x=0$ and $s=3$, we have $\hat{\zeta}(0,3) = \zeta(3)$. Taking successively $m=2, 3, 6$ in \eqref{eq zeta distrib}, we obtain
    \begin{align*}
    \begin{split}
        \zeta(3) + \hat{\zeta}(\tfrac12,3) & = \tfrac14 \zeta(3), \\
        \zeta(3) + \left(\hat{\zeta}(\tfrac13,3) + \hat{\zeta}(-\tfrac13,3)\right) & = \tfrac19 \zeta(3) \\
        \zeta(3) + \left(\hat{\zeta}(\tfrac16,3) + \hat{\zeta}(-\tfrac16,3)\right) + \left(\hat{\zeta}(\tfrac13,3) + \hat{\zeta}(-\tfrac13,3)\right) + \hat{\zeta}(\tfrac12,3) & = \tfrac{1}{36} \zeta(3).
    \end{split}
    \end{align*}
    Since $\CL_3(x) = \mathrm{Re}(\hat{\zeta}(x,3)) = \tfrac12(\hat{\zeta}(x,3) + \hat{\zeta}(-x,3))$, we deduce the desired values.
\end{proof}

We collect the values in Table~\ref{tab:qjrj}.
\begin{table}[ht]
    \centering
    \bgroup
    \def\arraystretch{1.5}
    \begin{tabular}{c|c|c|c}
    $j$ & $q_{5,j}$ & $q_{3,j}$ & $r_{3,j}$ \\
    \hline
    $1$ & $0$ & $-\tfrac{1}{144}$ & $-\tfrac{\zeta(3)}{192}$\\
    $2$ & $-\tfrac{17}{216}$ & $-\tfrac{1}{27}$ & $ -\frac{13 \zeta(3)}{576}$ \\
    $3$ & $-\tfrac{2}{27}$ & $-\tfrac{49}{216}$ & $-\frac{11 \zeta(3)}{96}$
    \end{tabular}
    \egroup
    \caption{The numbers $q_{5,j}$, $q_{3,j}$ and $r_{3,j}$}
    \label{tab:qjrj}
\end{table}

We now consider the functions $F^{(4)}$ and $F^{(2)}$ and their Mellin values.

\begin{lemma}
    Let $(x_1,x_2) \in \{0, 3\} \times \Z/6\Z$. Then:
    \begin{enumerate}
        \item The series $G^{(1)}_{(x_1,x_2)}(12\tau)$ is a modular form of weight $1$ on $\Gamma_1(12)$ with character $\chi_{-3}$, where $\chi_{-3}$ is induced by the non-trivial Dirichlet character modulo $3$.
        \item The series $G^{(2)}_{(x_1,x_2)}(12\tau)$ is a quasi-modular form of weight $2$ on $\Gamma_0(12)$ and depth $\leqslant 1$.
    \end{enumerate}
\end{lemma}

\begin{proof}
    \begin{enumerate}
    \item By Lemma \ref{lem E DFT}, it suffices to prove the assertion for the series $1_{(x_1,x_2)}(2\tau)$. We know a priori that $1_{(x_1,x_2)}$ is modular of weight $1$ on $\Gamma(6)$, and thus $1_{(x_1,x_2)}(2\tau)$ is modular on $\Gamma(12)$, but we can be more precise. Let $\gamma = (\begin{smallmatrix} a & b \\ c & d \end{smallmatrix}) \in \Gamma_0(12)$. Using Lemma \ref{lem Ek modular}, we have
    \begin{align*}
        1_{(x_1,x_2)}(2 (\gamma \tau)) & = 1_{(x_1,x_2)} \left(\begin{pmatrix} a & 2b \\ c/2 & d \end{pmatrix} \cdot 2\tau\right) \\
        & = (c\tau+d) \cdot 1_{(ax_1+(c/2)x_2, 2bx_1 + dx_2)}(2\tau) \\
        & = (c\tau+d) 1_{(x_1, dx_2)}(2\tau),
    \end{align*}
    since $a$ is odd and $c/2$ is divisible by $6$. Note that $(x_1, dx_2) = \pm (x_1,x_2)$ according to $d \equiv \pm 1 \bmod{6}$. Since $1_{-\bx} = - 1_\bx$, we obtain the result.
    
    \item If $x_1 = 3$, the same computation as in (1) shows that $G^{(2)}_{(x_1,x_2)}(12\tau)$ is modular of weight $2$ on $\Gamma_0(12)$. Now consider $x_1=0$. Note that $G^{(2)}_\bzero = -\tfrac{1}{12} E_2$, so $G^{(2)}_\bzero(12\tau)$ is quasi-modular of weight $2$ on $\Gamma_0(12)$ and depth $1$. It therefore suffices to deal with $G^{(2)}_{(0,x_2)}(12\tau) - G^{(2)}_\bzero(12\tau)$. By Lemma \ref{lem E DFT}, this function is a linear combination of the series $2_{(0,t)}(2\tau)$ with $t \in \Z/6\Z$, $t \neq 0$. For these series, we can use Lemma \ref{lem Ek modular} and the same argument applies. \qedhere
    \end{enumerate}
\end{proof}

\begin{corollary}
    Let $(x_1,y_1,z_1) \in \{(0,0,0), (0,3,3), (3,3,0)\} \bmod{6}$ and $x_2, y_2, z_2 \in \Z/6\Z$. Then:
    \begin{enumerate}
        \item The function $F^{(2)}(12\tau)$ in Definition \ref{def F2} is a modular form of weight $2$ on $\Gamma_0(12)$.
        \item The function $F^{(4)}(12\tau)$ in Definition \ref{def F4} is a quasi-modular form of weight $4$ on $\Gamma_0(12)$ and depth $\leqslant 2$.
    \end{enumerate}
\end{corollary}

The space $M_2(\Gamma_0(12))$ consists of Eisenstein series only. It has dimension $5$ and a basis is given by
\begin{equation*}
    e^{(2)}_d(\tau) = 2_\bzero(\tau) - d \cdot 2_\bzero(d\tau) \qquad (d \in \{2,3,4,6,12\}).
\end{equation*}
We can decompose each $F^{(2)}_j(12\tau)$ in this basis by looking at the Fourier coefficients and solving a linear system. In fact, computing the first $5$ Fourier coefficients is enough, as the $5 \times 5$ matrix given by the first $5$ coefficients of the various series $e^{(2)}_d$ is invertible. We obtain the following decompositions.

\begin{table}[ht]
    \centering
    \bgroup
    \def\arraystretch{1.5}
    \begin{tabular}{c|c|c|c|c|c}
    $j$ & $e^{(2)}_2$ & $e^{(2)}_3$ & $e^{(2)}_4$ & $e^{(2)}_6$ & $e^{(2)}_{12}$ \\
    \hline
    $1$ & $\tfrac{17}{288}$ & $\tfrac16$ & $-\frac{11}{576}$ & $-\tfrac{23}{96}$ & $\tfrac{17}{192}$ \\
    $2$ & $-\tfrac{61}{288}$ & $-\tfrac{1}{12}$ & $\tfrac{17}{576}$ & $\tfrac{31}{96}$ & $-\tfrac{9}{64}$ \\
    $3$ & $-\tfrac{205}{288}$ & $0$ & $\tfrac{73}{192}$ & $\tfrac{17}{32}$ & $-\tfrac{49}{192}$
    \end{tabular}
    \egroup
    \caption{Decomposition of $F^{(2)}_j(12\tau)$}
    \label{tab:F2j}
\end{table}

A basis of the space $\tilde{M}_4(\Gamma_0(12))$ of quasi-modular forms of weight $4$ on $\Gamma_0(12)$ can be made explicit as follows. By \cite[Proposition 20(iii)]{Zag08}, every such quasi-modular form $F$ can be written uniquely as
\begin{equation*}
    F = F_0 + D(F_1) + c D(2_\bzero),
\end{equation*}
with $F_0 \in M_4(\Gamma_0(12))$, $F_1 \in M_2(\Gamma_0(12))$, $c \in \C$, and $D(f) = q \cdot \frac{df}{dq} = \frac{1}{2\pi i} f'$, where $f'$ is the usual derivative of a holomorphic function on $\h$. The space $M_4(\Gamma_0(12))$ decomposes into a $6$-dimensional Eisenstein subspace and a $3$-dimensional cuspidal subspace. A basis is given by
\begin{equation*}
    \begin{split}
    & e^{(4)}_d(\tau) = 4_\bzero(d\tau) \qquad (d \in \{1,2,3,4,6,12\}), \\
    & f^{(4)}_6, \; f^{(4)}_{6,2}, \; f^{(4)}_{12},
    \end{split}
\end{equation*}
where $f^{(4)}_6 =$ \href{https://www.lmfdb.org/ModularForm/GL2/Q/holomorphic/6/4/a/a/}{6.4.a.a} is the unique newform in $S_4(\Gamma_0(6))$, $f^{(4)}_{6,2}(\tau) = f^{(4)}_6(2\tau)$, and $f^{(4)}_{12} =$ \href{https://www.lmfdb.org/ModularForm/GL2/Q/holomorphic/12/4/a/a/}{12.4.a.a} is the unique newform in $S_4(\Gamma_0(12))$, in the notation of the LMFDB \cite{LMFDB}. It follows that $\tilde{M}_4(\Gamma_0(12))$ has dimension $9 + 5 + 1 = 15$.

We can decompose each $F^{(4)}_j(12\tau)$ in the above basis by computing its Fourier coefficients, as in the case of $F^{(2)}_j$. The $19 \times 15$ matrix obtained by taking the first $19$ Fourier coefficients of each basis element has rank $15$, so it suffices to look at the first $19$ Fourier coefficients. The decomposition of $F^{(4)}_j(12\tau)$ is given in the two tables below.

\begin{table}[ht]
    \centering
    \bgroup
    \def\arraystretch{1.5}
    \begin{tabular}{c|c|c|c|c|c|c|c|c|c}
    $j$ & $f^{(4)}_6$ & $f^{(4)}_{6,2}$ & $f^{(4)}_{12}$ & $e^{(4)}_1$ & $e^{(4)}_{2}$ & $e^{(4)}_{3}$ & $e^{(4)}_{4}$ & $e^{(4)}_{6}$ & $e^{(4)}_{12}$ \\
    \hline
    $1$ & $\tfrac29$ & $-\tfrac19$ & $0$ & $0$ & $0$ & $0$ & $0$ & $0$ & $0$ \\
    $2$ & $-\tfrac25$ & $\tfrac15$ & $0$ & $\tfrac{1}{20}$ & $-\tfrac{281}{180}$ & $-\tfrac{1}{20}$ & $-\tfrac{1037}{720}$ & $\tfrac{641}{180}$ & $-\tfrac{403}{720}$ \\
    $3$ & $-\tfrac{83}{90}$ & $\tfrac{83}{180}$ & $0$ & $-\tfrac{1}{60}$ & $-\tfrac{1781}{360}$ & $\tfrac{1}{60}$ & $\tfrac{253}{90}$ & $\tfrac{1301}{360}$ & $-\tfrac{133}{90}$ \\
    \end{tabular}
    \egroup
    \caption{The modular part of $F^{(4)}_j(12\tau)$}
    \label{tab:F4j-1}
\end{table}

\begin{table}[ht]
    \centering
    \bgroup
    \def\arraystretch{1.5}
    \begin{tabular}{c|c|c|c|c|c|c}
    $j$ & $D(e^{(2)}_2)$ & $D(e^{(2)}_3)$ & $D(e^{(2)}_4)$ & $D(e^{(2)}_6)$ & $D(e^{(2)}_{12})$ & $D(2_\bzero)$ \\
    \hline
    $1$ & $\tfrac{97}{48}$ & $\tfrac{4}{3}$ & $-\tfrac{7}{12}$ & $-\tfrac{21}{16}$ & $-\tfrac{1}{8}$ & $-\tfrac{13}{2}$ \\
    $2$ & $-\tfrac{335}{48}$ & $-1$ & $-\tfrac{67}{96}$ & $\tfrac{403}{144}$ & $\tfrac{829}{288}$ & $\tfrac{269}{6}$ \\
    $3$ & $-\tfrac{1133}{48}$ & $-\tfrac{4}{3}$ & $\tfrac{37}{8}$ & $-\tfrac{19}{144}$ & $\tfrac{136}{9}$ & $\tfrac{1147}{6}$
    \end{tabular}
    \egroup
    \caption{The non-modular part of $F^{(4)}_j(12\tau)$}
    \label{tab:F4j-2}
\end{table}

We now compute the associated Mellin values $\mathcal{M}(F^{(2)}_j,-1)$ and $\mathcal{M}(F^{(4)}_j,-1)$.

\begin{lemma}
    We have
    \begin{align*}
        \mathcal{M}(2_\bzero,s) = -2 (2\pi)^{-s} \Gamma(s) \zeta(s) \zeta(s-1), \\
        \mathcal{M}(4_\bzero,s) = -2 (2\pi)^{-s} \Gamma(s) \zeta(s) \zeta(s-3)
    \end{align*}
    Furthermore, we have
    \begin{align*}
        \mathcal{M}(2_\bzero,-1) & = -\frac{\pi}{3} \zeta'(-2), & \mathcal{M}(2_\bzero,-2) & = -\frac{\pi^2}{30} \zeta'(-2), \\
        \mathcal{M}(4_\bzero,-1) & = -\frac{\pi}{3} \zeta'(-4)
    \end{align*}
\end{lemma}

\begin{proof}
    The first two identities follow from the $q$-expansion \eqref{eq Fourier kx} of $2_\bzero$ and $4_\bzero$. As $s \to -1$, we have
    \begin{equation*}
        \Gamma(s) \zeta(s-1) \sim -\frac{1}{s+1} \zeta(s-1) \to -\zeta'(-2).
    \end{equation*}
    Since $\zeta(-1) = -\frac{1}{12}$, we get $\mathcal{M}(2_\bzero,-1) = -\frac{\pi}{3} \zeta'(-2)$. Similarly, we have $\Gamma(s) \zeta(s) \to \frac12 \zeta'(-2)$ as $s \to -2$, and the identity $\zeta(-3) = \frac{1}{120}$ gives $\mathcal{M}(2_\bzero,-2) = -\frac{\pi^2}{30} \zeta'(-2)$. The last identity is proved in the same way.
\end{proof}

\begin{lemma} \label{lem Mellin}
    Let $f$ be a function on $\imaxis$ admitting a generalised Mellin transform $\mathcal{M}(f(\tau),s)$. Then, for any integer $d \geqslant 1$, we have $\mathcal{M}(f(d\tau),s) = d^{-s} \mathcal{M}(f(\tau),s)$. If in addition $f$ is the restriction of a holomorphic function on $\h$, then we have $\mathcal{M}(Df,s) = \frac{s-1}{2\pi} \mathcal{M}(f,s-1)$.
\end{lemma}

\begin{proof}
    The first identity can be checked directly using the definition of the Mellin transform. The second one follows from integrating by parts.
\end{proof}

We deduce the following Mellin values for Eisenstein series, and their derivatives.

\begin{lemma} \label{lem Mellin ed}
    For an integer $d \geqslant 1$, we have
    \begin{align*}
        \mathcal{M}(e^{(2)}_d,-1) & = \frac{d^2-1}{3} \pi \zeta'(-2), & \mathcal{M}(e^{(4)}_d,-1) & = -\frac{d}{3} \pi \zeta'(-4), \\
        \mathcal{M}(D e^{(2)}_d,-1) & = \frac{1-d^3}{30} \pi \zeta'(-2), & \mathcal{M}(D(2_\bzero),-1) & = \frac{1}{30} \pi \zeta'(-2). \\
    \end{align*}
\end{lemma}

Together with Table \ref{tab:F2j}, Lemma \ref{lem Mellin ed} allows us to compute $\mathcal{M}(F^{(2)}_j,-1)$. We find
\begin{equation} \label{eq Mellin F2}
    \begin{split}
    \mathcal{M}(F^{(2)}_1,-1) & = \tfrac{11}{72} \pi \zeta'(-2), \\
    \mathcal{M}(F^{(2)}_2,-1) & = -\tfrac{29}{108} \pi \zeta'(-2), \\
    \mathcal{M}(F^{(2)}_3,-1) & = -\tfrac{43}{108} \pi \zeta'(-2).
    \end{split}
\end{equation}

We now turn to the Mellin value of the quasi-modular form $F^{(4)}_j$, whose decomposition is given in Tables \ref{tab:F4j-1} and \ref{tab:F4j-2}. By Lemma \ref{lem Mellin}, we have $\mathcal{M}(f^{(4)}_{6,2},-1) = 2 \mathcal{M}(f^{(4)}_6,-1)$, so that the cusp forms do not contribute to $\mathcal{M}(F^{(4)}_j,-1)$. From Lemma \ref{lem Mellin ed}, we get
\begin{equation} \label{eq Mellin F4}
    \begin{split}
    \mathcal{M}(F^{(4)}_1,-1) & = \tfrac{17}{15} \pi \zeta'(-2), \\
    \mathcal{M}(F^{(4)}_2,-1) & = -\tfrac{17}{108} \pi \zeta'(-4) - \tfrac{1229}{90} \pi \zeta'(-2), \\
    \mathcal{M}(F^{(4)}_3,-1) & = -\tfrac{4}{27} \pi \zeta'(-4) - \tfrac{11933}{180} \pi \zeta'(-2).
    \end{split}
\end{equation}

Putting together Theorem \ref{thm R Lvalue}, Proposition \ref{pro relations R}, Table \ref{tab:qjrj}, \eqref{eq Mellin F2} and \eqref{eq Mellin F4}, we obtain the following equations for the integration constants $\kappa_{x_1,y_1,z_1}$:
\begin{equation*}
\begin{cases}
& 3 \kappa_{0,0,0} -3 \kappa_{\tfrac12,\tfrac12,0} = -\tfrac{1}{96} \\
& -20 \kappa_{0,0,0} + 17 \kappa_{\tfrac12,\tfrac12,0} = -\tfrac{103}{1440} \\
& -75 \kappa_{0,0,0} + 25 \kappa_{\tfrac12,\tfrac12,0} - 22 \kappa_{0,\tfrac12,\tfrac12} = \tfrac{49}{180}.
\end{cases}
\end{equation*}
This linear system admits a unique solution, given in the following theorem.

\begin{theorem} \label{thm constants}
    The integration constants $\kappa_{x_1,y_1,z_1}$ in Theorem \ref{thm R Lvalue} are
    \begin{equation*}
    \kappa_{0,0,0} = -\tfrac{1}{240}, \qquad \kappa_{\tfrac12,\tfrac12,0} = -\tfrac{1}{1440}, \qquad \kappa_{0,\tfrac12,\tfrac12} = \tfrac{1}{960}.
    \end{equation*}
\end{theorem}

\section{Proof of the Rodriguez Villegas conjecture} \label{sec proof}

We may now finish the proof of Theorem \ref{main thm}. By Proposition \ref{prop tripleEis}, it is sufficient to compute the combination $\Lambda(B_2,G_3,G_3)-\Lambda(A_2,F_3,F_3)$. We first express it as a linear combination of values $R(t)$ in level $6$.

\begin{proposition}
    We have
    \begin{equation} \label{eq A2F3B2G3}
    \Lambda(B_2,G_3,G_3)-\Lambda(A_2,F_3,F_3) = 8 \sum_t a(t) R(t),
    \end{equation}
    where the sum is over triples $t = (\bx,\by,\bz)$ in $((\Z/6\Z)^2)^3$, and the coefficients $a(t)$ are given by
\begin{center}\small
\begin{tabular}{c|c}
$a(t)$ & $\bx,\by,\bz$ \\
\hline
$20$ & $(0,1),(0,1),(0,4)$ \\
$-20$ & $(3,1),(0,4),(3,1)$ \\
$8$ & $(0,1),(0,2),(0,3)$ \\
$-8$ & $(3,1),(0,2),(3,3)$ \\
$26$ & $(0,1),(3,1),(3,4)$ \\
$-26$ & $(3,1),(0,1),(3,4)$ \\
$49$ & $(0,2),(0,1),(0,3)$ \\
$-49$ & $(0,2),(3,1),(3,3)$ \\
$22$ & $(0,2),(0,5),(0,5)$ \\
$-22$ & $(0,2),(3,5),(3,5)$ \\
$57$ & $(0,3),(0,1),(0,2)$ \\
$-57$ & $(3,3),(0,2),(3,1)$
\end{tabular}
\end{center}
\end{proposition}

\begin{proof}
    By definition of $A_2, F_3, B_2, G_3$ in Section \ref{sec m5 MEV}, the left-hand side of \eqref{eq A2F3B2G3} is a linear combination of triple Eisenstein values $\Lambda(\bx,\by,\bz)$ with $\bx,\by,\bz \in \{0,3\} \times \{1,2\} \bmod{6}$. An AI-assisted computation shows that the difference between the two sides of \eqref{eq A2F3B2G3} lies in the span of the parity relations $2_{-\bx} = 2_\bx$ and $3_{-\bx} = -3_\bx$, together with the distribution relations of Corollary \ref{cor distrib}.
\end{proof}

It remains to evaluate the right-hand side of \eqref{eq A2F3B2G3} using Theorem \ref{thm R Lvalue}, taking into account the integration constants in Theorem \ref{thm constants}. We find
\begin{align*}
    & \Lambda(B_2,G_3,G_3) - \Lambda(A_2,F_3,F_3) \\
    & = -\frac{i}{4\pi^2} \left(\mathcal{M}(F^{(4)},-1) + \mathcal{M}(F^{(2)},-1)\right) + \frac{i}{2\pi} q_5 \cdot \zeta'(-4) + \frac{i}{2\pi} q_3 \cdot \zeta'(-2) + \frac{i}{2\pi^3} r_3,
\end{align*}
where:
\begin{itemize}
    \item $F^{(4)}(12\tau)$ is the quasi-modular form of weight $4$ on $\Gamma_0(12)$ given in Table~\ref{tab:decomp F4};
    \begin{table}[ht]
    \bgroup
    \def\arraystretch{1.5}
    \begin{tabular}{c|c|c|c|c|c|c|c|c}
     $f^{(4)}_6$ & $f^{(4)}_{6,2}$ & $f^{(4)}_{12}$ & $D(e^{(2)}_2)$ & $D(e^{(2)}_3)$ & $D(e^{(2)}_4)$ & $D(e^{(2)}_6)$ & $D(e^{(2)}_{12})$ & $D(2_\bzero)$ \\
    \hline
    $-\tfrac{26}{3}$ & $3$ & $0$ & $\tfrac{7}{3}$ & $-\tfrac{13}{9}$ & $\tfrac{79}{8}$ & $\tfrac{233}{36}$ & $-\tfrac{47}{24}$ & $-\tfrac{353}{18}$ \\
    \end{tabular}
    \egroup
    \caption{The decomposition of $F^{(4)}(12\tau)$}
    \label{tab:decomp F4}
    \end{table}

    \item $F^{(2)}(12\tau)$ is the modular form of weight $2$ on $\Gamma_0(12)$ given in Table \ref{tab:decomp F2};
    \begin{table}[ht]
    \centering
    \bgroup
    \def\arraystretch{1.5}
    \begin{tabular}{c|c|c|c|c}
    $e^{(2)}_2$ & $e^{(2)}_3$ & $e^{(2)}_4$ & $e^{(2)}_6$ & $e^{(2)}_{12}$ \\
    \hline
    $-\tfrac{61}{6}$ & $-\tfrac{13}{3}$ & $\tfrac{53}{24}$ & $\tfrac{89}{6}$ & $-\tfrac{55}{8}$
    \end{tabular}
    \egroup
    \caption{Decomposition of $F^{(2)}(12\tau)$}
    \label{tab:decomp F2}
    \end{table}

    \item $q_5 = 0$ and $q_3 = \tfrac{905}{72}$;

    \item $r_3 = -\tfrac{21}{32} \CL_3(\tfrac16) - \tfrac{97}{64} \CL_3(\tfrac13) - \tfrac{19}{24} \CL_3(\tfrac12)$.

\end{itemize}

Using $\zeta'(-2) = -\tfrac{1}{4\pi^2} \zeta(3)$ and Lemma \ref{lem Cl3}, we get
\begin{equation*}
    \frac{i}{2\pi} q_5 \cdot \zeta'(-4) + \frac{i}{2\pi} q_3 \cdot \zeta'(-2) + \frac{i}{2\pi^3} r_3 = - \tfrac{67}{64} \frac{i \zeta(3)}{\pi^3}.
\end{equation*}

The Mellin values $\mathcal{M}(F^{(4)},-1)$ and $\mathcal{M}(F^{(2)},-1)$ are computed using Lemma \ref{lem Mellin ed}. We find
\begin{align*}
    \mathcal{M}(F^{(4)},-1) & = -\tfrac29 \mathcal{M}(f^{(4)}_6,-1) + \tfrac{137}{36} \pi \zeta'(-2) = -\tfrac29 \mathcal{M}(f^{(4)}_6,-1) - \tfrac{137}{144 \pi} \zeta(3), \\
    \mathcal{M}(F^{(2)},-1) & = -\tfrac{124}{9} \pi \zeta'(-2) = \tfrac{31}{9 \pi} \zeta(3).
\end{align*}
Combining, we obtain
\begin{equation*}
    \Lambda(B_2,G_3,G_3) - \Lambda(A_2,F_3,F_3) = \frac{i}{18\pi^2} \mathcal{M}(f^{(4)}_6,-1) - \frac{7}{72} \frac{i\zeta(3)}{\pi^3}.
\end{equation*}
Substituting into Proposition \ref{prop tripleEis}, we deduce
\begin{equation*}
    m_5 = \frac{4}{\pi} \mathcal{M}(f^{(4)}_6,-1).
\end{equation*}
Since $\mathcal{M}(f^{(4)}_6,s) = (2\pi)^{-s} \Gamma(s) L(f^{(4)}_6,s)$, we have $\mathcal{M}(f^{(4)}_6,-1) = -2\pi L'(f^{(4)}_6,-1)$. This finishes the proof of Theorem \ref{main thm}.

\end{document}